\documentclass[a4paper,twoside,11pt,reqno]{amsart}
\usepackage[T1]{fontenc}

\usepackage[headings]{fullpage}
\usepackage{lmodern}
\usepackage{microtype}
\usepackage{amsmath}
\usepackage{amsthm}
\usepackage{amssymb}
\usepackage{xcolor}
\usepackage[hypertexnames=false]{hyperref}
\usepackage{thmtools}
\hypersetup{colorlinks=true,linkcolor=red,citecolor=black,urlcolor=black}
\usepackage{mathrsfs}
\usepackage{enumitem}
\usepackage{tikz-cd}
\usepackage{aliascnt}
\usepackage[capitalize]{cleveref}
\theoremstyle{definition}
\newtheorem{defi}{Definition}[section]

\newtheorem{rem}[defi]{Remark}

\theoremstyle{plain}
\newtheorem*{thm*}{Theorem}
\newtheorem{thm}[defi]{Theorem}
\newtheorem{lem}[defi]{Lemma}
\newtheorem{cor}[defi]{Corollary}
\newtheorem{prop}[defi]{Proposition}
\newtheorem*{prop*}{Proposition}
\newtheorem*{conj*}{Conjecture}

\renewcommand{\ss}{\mathrm{ss}}
\newcommand{\Sel}{\mathrm{Sel}}
\newcommand{\Leg}{\mathrm{Leg}}

\newcommand{\pr}{\mathrm{pr}}

\newcommand{\cusp}{\mathrm{cusp}}
\newcommand{\fcov}{\mathrm{f\text{-}cov}}
\newcommand{\rat}{\mathrm{rat}}

\newcommand{\aadelic}{\mathrm{a.\text{-}adelic}}
\newcommand{\adelic}{\mathrm{adelic}}
\newcommand{\bir}{\mathrm{bir}}
\renewcommand{\P}{\mathbb{P}}

\newcommand{\C}{\mathbb{C}}

\newcommand{\G}{\mathbb{G}}

\newcommand{\Q}{\mathbb{Q}}
\newcommand{\Z}{\mathbb{Z}}
\newcommand{\F}{\mathbb{F}}
\newcommand{\A}{\mathbb{A}}
\newcommand{\id}{\mathrm{id}}
\renewcommand{\H}{\mathrm{H}}
\renewcommand{\o}{\mathcal{O}}
\newcommand{\lisim}{\overset{\sim}{\longrightarrow}}
\DeclareMathOperator{\GL}{GL}

\DeclareMathOperator{\spec}{Spec}
\DeclareMathOperator{\Frob}{Frob}
\DeclareMathOperator{\im}{im}

\DeclareMathOperator{\tr}{tr}

\DeclareMathOperator{\Hom}{Hom}
\DeclareMathOperator{\End}{End}
\DeclareMathOperator{\Gal}{Gal}
\DeclareMathOperator{\Aut}{Aut}

\newcommand{\Ell}{\mathrm{Ell}}
\newcommand{\iso}{\simeq}
\newcommand{\bp}{\begin{proof}}
	\newcommand{\ep}{\end{proof}}
\newcommand{\be}{\begin{enumerate}}
	\newcommand{\ee}{\end{enumerate}}
\renewcommand{\epsilon}{\varepsilon}
\renewcommand{\phi}{\varphi}
\renewcommand{\l}{\ell}
\newcommand\restr[2]{{
		\left.\kern-\nulldelimiterspace 
		#1 
		\vphantom{\big|} 
		\right|_{#2} 
}}

\newcommand{\U}{\mathcal{U}}

\newcommand{\V}{\mathcal{V}}

\begin{document}
	\title{A  \texorpdfstring{$\GL_2$}{GL(2)}-characterization of the birational section conjecture over \texorpdfstring{$\Q$}{Q}}
	\author{Benjamin Steklov}
	\address{Benjamin Steklov, Institut f\"ur Mathematik, Goethe--Universit\"at Frankfurt, Robert-Mayer-Str.~6--8, 60325~Frankfurt am Main, Germany}
	\email{steklov@math.uni-frankfurt.de}
	\date{\today} 
	
				\begin{abstract}
	For every prime $\l\geq 5$ and every smooth curve over $\Q$, we construct a $\GL_2(\Q_\l)$\nobreakdash-valued representation of the absolute Galois group of its function field such that a birational section $s$ is geometric if and only if the pullback along $s$ is either residually reducible or irreducible with finite conductor. This is deduced from an analogous characterization of the geometric sections among the birationally liftable sections of $\P^1\setminus \{0,1,\infty\}$ over $\Q$ in terms of the $\l$-adic representations arising from the Legendre family of elliptic curves.
		\end{abstract}
			\maketitle
	\tableofcontents

	\section{Introduction}
Let $V$ be a geometrically connected variety over a field of characteristic zero $k$. Associated to $V/k$ we have a short 
exact sequence of \'etale fundamental groups
\[
\pi_1(V/k)\colon \quad
1 \to \pi_1(\overline{V})\to \pi_1(V)\to \Gal_k\to 1,
\]
where $\overline{V}=V_{\bar{k}}$. We denote the set of 
$\pi_1(\overline{V})$-conjugacy classes of sections of this 
sequence by $\mathscr{S}_{\pi_1(V/k)}$. When $V$ is a curve with smooth completion $V\subset X$, a section  $s \in\mathscr{S}_{\pi_1(V/k)}$ is called
\textit{geometric} if it arises from a $k$-rational point of $V$ or $k$-rational cusp lying in $X\setminus V$.

In his letter to Faltings in 1983, Grothendieck conjectured the following.
\newtheorem*{sectionconj}{Section conjecture}
\begin{sectionconj}[Grothendieck, \cite{grothendieckLetterFaltingsTranslation1997}]
Let $V$ be a hyperbolic curve 
over a finitely generated extension $k/\Q$. Then every section $s \in\mathscr{S}_{\pi_1(V/k)}$ is geometric.
\end{sectionconj}
Let $V/k$ be a  geometrically connected curve with function field $k(V)$. We have an exact sequence 
\[\pi_1(k(V)/k) \colon 1 \to \Gal_{\overline{k}(V)}\to \Gal_{k(V)} \to \Gal_k \to 1, \]
whose  conjugacy classes of sections are denoted by $\mathscr{S}_{\pi_1(k(V)/k)}$.  The elements of $\mathscr{S}_{\pi_1(k(V)/k)}$ are called \textbf{birational sections}. A $k$-rational point $x \in X(k)$ determines a decomposition subgroup 
\[D_x \subset  \Gal_{k(X)} =  \Gal_{k(V)},  \]
well-defined up to conjugacy. A birational section $s \in \mathscr{S}_{\pi_1(k(V)/k)}$ is called geometric if
\[s(\Gal_k) \subset D_x\]
for some $x\in X(k)$.  Every \emph{geometric} section $s\in\mathscr{S}_{\pi_1(V/k)}$ lifts to a geometric birational section along 
the natural surjection $\Gal_{k(V)}\twoheadrightarrow\pi_1(V)$. The subset of \textit{birationally 
	liftable} sections is defined as
\[
\mathscr{S}^\bir_{\pi_1(V/k)}
:=\im\left(
\mathscr{S}_{\pi_1(k(V)/k)}
\longrightarrow
\mathscr{S}_{\pi_1(V/k)}
\right).
\]
In particular, a birationally liftable section $s\in\mathscr{S}^{\bir}_{\pi_1(V/k)}$ admits a lift  $s_U\in\mathscr{S}^{\bir}_{\pi_1(U/k)}$ along any dense open $i\colon U \hookrightarrow V$.  The \textit{birational section conjecture} predicts that, over 
finitely generated extensions $k/\Q$, every birational section is geometric.

For any curve $V/\Q$ and prime $\l\geq 5$, we construct a representation 
\[ \rho_{V,\l} \colon \Gal_{\Q(V)} \longrightarrow \GL_2(\Q_\l)\]
such that the geometric sections in $\mathscr{S}_{\pi_1(\Q(V)/\Q)}$ are characterized purely in terms of the behaviour of the pullback $\rho_{s,\l}:=\rho_{V,\l} \circ s$. 

A non-constant rational map $f\colon V\dashrightarrow \P^1_k$ induces a map of birational sections 
\[f \colon \mathscr{S}_{\pi_1(k(V)/k)}\longrightarrow \mathscr{S}_{\pi_1(k(\P^1)/k)}, \quad s \longmapsto f(s)\]and $s$ is geometric if and only if $f(s)$ is, see Lemma \ref{lem:geometricityalongrationalmap}.  In particular, it suffices to treat the case of $X=\P^1_\Q$ and construct $\rho_{V,\l}=\rho_{V,f,\l}$ by restriction along $f\colon \Gal_{\Q(V)} \hookrightarrow \Gal_{\Q(\P^1)}$.
\subsection{Results}

We consider the Legendre family of elliptic curves 
\[\mathcal{E}_{\mathrm{Leg}}\colon y^2=x(x-1)(x-\lambda), \quad \lambda \in \P^1_\Q \setminus \{0,1,\infty\}. \]
For a prime $\l$, the $\l$-adic Tate module of the Legendre family defines a representation 
\[ \rho_{\mathcal{E}_{\mathrm{Leg}},\l} \colon \pi_1(\P^1_\Q \setminus \{0,1,\infty\}) \longrightarrow \GL_2(\Z_\l).\]
To a section $s \in \mathscr{S}_{\pi_1(\P^1_\Q \setminus \{0,1,\infty\}/\Q)}$ we associate a Galois representation by defining
\[\rho_{s,\l}:= \rho_{\mathcal{E}_{\mathrm{Leg}},\l} \circ s\colon \Gal_\Q \longrightarrow \GL_2(\Z_\l). \]
The importance of this construction has been noted by Hoshi \cite{hoshiConditionalResultsBirational2014} and Stix \cite{stixBirationalSectionConjecture2015}. 

We prove the following.
 \newtheorem*{theoremA}{Theorem A}
\begin{theoremA}[see \cref{thm:mainresultforbsc}]
A birationally liftable section $s \in   \mathscr{S}^\mathrm{bir}_{\pi_1(\P^1_\Q \setminus \{0,1,\infty\}/\Q)}$ is geometric if and only if  one of the following holds:
	\be[label=\textup{(\roman*)}]
	\item The residual representation $\overline{\rho}_{s,\l}$ is reducible for some prime $\l\geq 5$.
	\item The $\l$-adic representation $\rho_{s,\l}\otimes \Q_\l$ is irreducible and unramified outside finitely many primes for some $\l\geq 5$.
	\ee 
\end{theoremA}
 Since the reducibility of $\overline{\rho}_{s,\l}$ is determined by $\rho_{s,\l}\otimes \Q_\l$, Theorem A gives a description of the geometric sections $s \in \mathscr{S}^\mathrm{bir}_{\pi_1(\P^1_\Q \setminus \{0,1,\infty\}/\Q)}$ solely in terms of the behaviour of the pullback along $s$ of the $\l$-adic representation \[\rho_{\mathcal{E}_{\mathrm{Leg}},\l}\otimes \Q_\l \colon \pi_1(\P^1_\Q \setminus \{0,1,\infty\})\longrightarrow \GL_2(\Q_\l)\] for any fixed $\l\geq 5$.

Let $V/\Q$ be a geometrically connected curve. Pulling back $\rho_{\mathcal{E}_{\mathrm{Leg}},\l}$ along a rational map $f\colon  V\dashrightarrow \P_\Q^1$ we obtain a representation 
\[ \rho_{V,f,\l}\colon \Gal_{\Q(V)} \longrightarrow \GL_2(\Z_\l). \]
Thus, a birational section $s \in  \mathscr{S}_{\pi_1(\Q(V)/\Q)}$ determines a Galois representation
\[\rho_{s,f,\l}:=\rho_{V,f,\l}\circ s \colon \Gal_\Q \longrightarrow \GL_2(\Z_\l).\] As a consequence, we obtain a new characterization of the birational section conjecture over $\Q$.
 \newtheorem*{theoremB}{Theorem B}
\begin{theoremB}[See \cref{thm:bscforallcurves}]
	Let $V/\Q$ be a geometrically connected curve and $s \in  \mathscr{S}_{\pi_1(\Q(V)/\Q)}$ a birational section. Then $s$ is geometric if and only if for some (equivalently, for every) non\nobreakdash-constant rational map $f\colon  V\dashrightarrow \P_\Q^1$ one of the following holds:
	\be[label=\textup{(\roman*)}]
\item The residual representation $\overline{\rho}_{s,f,\l}$ is reducible for some prime $\l\geq 5$.
\item The $\l$-adic representation $\rho_{s,f,\l}\otimes \Q_\l$ is irreducible and unramified outside finitely many primes for some $\l\geq 5$.
\ee 
\end{theoremB}
In fact, Theorems A and B are deduced from a more precise result, which we now explain. Let $V$ be a hyperbolic curve over a number field $k$. A section
$s\in\mathscr{S}_{\pi_1(V/k)}$ is called \emph{Selmer} if its
base change $s_{k_v} \in \mathscr{S}_{\pi_1(V_{k_v}/k_v)}$ is geometric for every place $v$ of $k$.
We denote the subset of Selmer sections by
$\mathscr{S}^{\mathrm{Sel}}_{\pi_1(V/k)}$. By a result of Koenigsmann \cite{koenigsmannSectionConjectureAnabelian2005}, every birationally liftable section
is Selmer, see \cite[Proposition 1]{stixBirationalSectionConjecture2015}. Thus, we have inclusions
\[
\mathscr{S}^{\bir}_{\pi_1(V/k)}
\subset
\mathscr{S}^{\mathrm{Sel}}_{\pi_1(V/k)}
\subset
\mathscr{S}_{\pi_1(V/k)}.
\]
For any dense open $i\colon U\subset \P^1_\Q \setminus \{0,1,\infty\}$ and a section $s \in \mathscr{S}_{\pi_1(U/\Q)}$, we obtain a section $i(s) \in  \mathscr{S}_{\pi_1(\P^1_\Q \setminus \{0,1,\infty\}/\Q)}$ and set
\[ \rho_{s,\l}:= \rho_{i(s),\l}=\rho_{\mathcal{E}_{\mathrm{Leg}},\l} \circ i(s). \]

The  $j$-invariant of the Legendre family defines a finite morphism 
\[ j_{\mathrm{Leg}} \colon \P^1_\Q \setminus \{0,1,\infty\} \longrightarrow \A^1_\Q \]
and we denote by $i \colon U_0 \hookrightarrow \P^1_\Q \setminus \{0,1,\infty\}$ the dense open where $j_\Leg \neq 0$. 
 \newtheorem*{theoremC}{Theorem C}
\begin{theoremC}[see \cref{thm:resultonU_0}]
A Selmer section $s \in \mathscr{S}^\mathrm{Sel}_{\pi_1(U_0/\Q)}$ is geometric if and only if one of the following holds:
	\be[label=\textup{(\roman*)}]
	\item The residual representation $\overline{\rho}_{s,\l}$ is reducible for some prime $\l\geq 5$.
	\item The $\l$-adic representation $\rho_{s,\l}\otimes \Q_\l$ is irreducible and unramified outside finitely many primes for some $\l\geq 5$.
	\ee 
\end{theoremC} 
In particular, to prove Theorem A, birationally liftability is only necessary to obtain a Selmer lift to the fixed open $U_0 \subset \P^1_\Q \setminus \{0,1,\infty\}$. 
\begin{rem}
	Recently, OpenAI has announced a proof of the $p$-adic
	section conjecture \cite{OpenAI2026Section}.
	Assuming their result, every section of a hyperbolic
	curve over a number field is Selmer. Then Theorem C would provide a characterization of the geometric sections among the set of all sections $\mathscr{S}_{\pi_1(U_0/\Q)}$, which is infinite as $U_0$ has infinitely many rational points over $\Q$.
\end{rem}

\subsection{Outlook}
In view of Theorems A and B, the birational section conjecture over $\Q$ is reduced to proving that the Galois representation $\rho_{s,\l}$ associated to a non-cuspidal, birationally liftable section $s \in  \mathscr{S}^\mathrm{bir}_{\pi_1(\P^1_\Q \setminus \{0,1,\infty\}/\Q)}$ is unramified outside finitely many primes for some $\l\geq 5$, under the additional assumption that $\rho_{s,\l}\otimes \Q_\l$ is irreducible. Such a representation can only be ramified at a set of primes of density zero, see \cite[Theorem 1]{khareDensityRamifiedPrimes2001}. Even better,  the adelic point $\underline{x}(s)$ is integral for a set of density 1 of primes $p$, see  \cite[Theorem 10]{stixBirationalSectionConjecture2015}, which gives even better control over the local behaviour of $\rho_{s,\l}$ at unramified primes $p$. However, Ramakrishna \cite{ramakrishnaInfinitelyRamifiedGalois2000} has constructed surjective Galois representations $\Gal_\Q \to \GL_2(\Z_\l)$, which are ramified at infinitely many primes. Hence further arguments are needed to bridge the gap between finiteness and density zero.
\subsection{The method of proof and its limitations}
We now explain the proof of Theorem C and the reasons for the assumption $\l\geq 5$. Let $\Ell_\Q$ be the moduli stack of elliptic curves over $\Q$. The classifying morphism of the Legendre family 
\[\mathcal{E}_\Leg \colon \P^1_\Q \setminus \{0,1,\infty\} \longrightarrow \Ell_\Q\]
induces a map of sections
\[  \mathscr{S}_{\pi_1(\P^1_\Q \setminus \{0,1,\infty\}/\Q)}\longrightarrow   \mathscr{S}_{\pi_1(\Ell_\Q/\Q)}, \quad s \longmapsto s_\Ell.\]
We refer to \cref{sec:SCforDMcurves} on how the stack $\Ell_\Q$ is incorporated into the section conjecture. For a prime~$\l$, the $\l$-adic Tate module of the universal elliptic curve defines a monodromy representation 
\[ \rho_{\l} \colon \pi_1(\Ell_\Q) \longrightarrow \GL_2(\Z_\l).\]
For sections $t \in  \mathscr{S}_{\pi_1(\Ell_\Q/\Q)}$, we define 
\[\rho_{t,\l}:=\rho_\l \circ t \colon \Gal_\Q\longrightarrow \GL_2(\Z_\l).\]
Hence, for a section $s  \in \mathscr{S}_{\pi_1(\P^1_\Q \setminus \{0,1,\infty\}/\Q)}$, we have
\[ \rho_{s,\l} \iso \rho_{s_\Ell,\l}.\]
 Thus, the behaviour of $ \rho_{s,\l}$ only depends on the induced section $s_\Ell \in   \mathscr{S}_{\pi_1(\Ell_\Q/\Q)}$. Since the classifying morphism $\mathcal{E}_\Leg$ is finite \'etale, properties like being Selmer or geometric are satisfied by $s$ if and only if they are by $s_\Ell$, see \cite[Lemma 3.5]{steklovFermatsLastTheorem2026}.

 Let $s \in  \mathscr{S}^{\Sel}_{\pi_1(\P^1_\Q \setminus \{0,1,\infty\}/\Q)}$ be a Selmer section. Since the two-torsion of the Legendre family $\mathcal{E}_\Leg[2]$ is constant, the representation $\overline{\rho}_{s,2}$ is trivial. In particular, when $\overline{\rho}_{s,\l}$ is reducible for $\l\geq 3$, the induced  Selmer section $s_\Ell \in \mathscr{S}^\Sel_{\pi_1(\Ell_\Q/\Q)}$ lifts to the finite \'etale cover 
 \[ \mathcal{U}:=\mathcal{Y}(2)\times _{\Ell_\Q} \mathcal{Y}_0(\l) \longrightarrow \Ell_\Q,\]
 where $\mathcal{Y}(2)$ (resp. $ \mathcal{Y}_0(\l)$) is the modular curve over $\Q$ classifying elliptic curves with a full level $2$-structure (resp. a cyclic subgroup of order $\l$). There is an isomorphism $\mathcal{U} \iso \mathcal{Y}_0(4\l)$, which implies that the smooth completion of the coarse moduli space is the curve $X_0(4\l)$. Stoll \cite[Corollary 8.8.]{stollFiniteDescentObstructions2007} has proven that the finite descent obstruction cuts out the rational points of the curve $X_0(4\l)$, whenever $X_0(4\l)$ has genus at least $1$, which happens precisely when $\l\geq 5$. Then well-known arguments imply that $s_\Ell$ and hence $s$ must be geometric.

The main novelty of this paper thus lies in  proving that sections are geometric under the assumption of condition (ii).

The proof begins by studying Selmer sections  $s\in  \mathscr{S}^\Sel_{\pi_1(\Ell_\Q/\Q)}$ such that $\rho_{s,\l}\otimes \Q_\l$ is unramified outside finitely many primes. 

Let $k$ be a number field. For hyperbolic curves $V/k$ with smooth completion $V\subset X$, Stix \cite{stixBirationalSectionConjecture2015} defined the subset of adelic sections $ \mathscr{S}^{\adelic}_{\pi_1(V/k)}\subset  \mathscr{S}^{\Sel}_{\pi_1(V/k)}$, whose associated adelic point $\underline{x}(s) \in X(\A_k)_\bullet$ lies in the subset $V(\A_k)_\bullet \subset X(\A_k)_\bullet$.
A hyperbolic DM-curve $\U/k$ has a coarse moduli space $j\colon \U \to U$, with $U$ a curve over $k$ and smooth completion $U\subset X$. We extend the definition of associated adelic points to apply to hyperbolic DM-curves, which defines a map 
\[ \mathscr{S}^{\Sel}_{\pi_1(\U/k)} \longrightarrow X(\A_k)^\fcov_\bullet, \quad s \longmapsto \underline{x}(j(s)). \] 
Accordingly, adelic sections generalize to this setting and we define an intermediate set of \textit{almost adelic sections}
\[ \mathscr{S}^{\adelic}_{\pi_1(\U/k)}           \subset  \mathscr{S}^{\aadelic}_{\pi_1(\U/k)} \subset  \mathscr{S}^{\Sel}_{\pi_1(\U/k)},                           \]
where the local point $ \underline{x}(j(s))_v \in U(\o_{k_v})$ is integral at all but finitely many primes $v$ of $k$, but may take values in $X(k_v)$ for finitely many $v$.  

One immediately observes that if $s \in  \mathscr{S}^{\aadelic}_{\pi_1(\Ell_\Q/\Q)}$ is an almost adelic section, then $\rho_{s,\l}$ is unramified outside finitely many primes. A crucial ingredient is the following converse.

\begin{prop*}[See \cref{prop:almostadeliccharacterization}]
	Let $s \in \mathscr{S}^\Sel_{\pi_1(\Ell_\Q/\Q)}$ be a Selmer section. The following are equivalent.
\be[label=\textup{(\roman*)}]
		\item The section $s$ is almost adelic.
		\item There is an elliptic curve $E/\Q$ such that $\rho_{s,\l} \iso  \rho_{E,\l}$ for all primes $\l$. 
		\item For some prime $\l\geq 5$, the Galois representation $\rho_{s,\l}\otimes \Q_\l$ is unramified outside finitely many primes and irreducible.
	\ee
\end{prop*}
Here $\rho_{E,\l}\colon \Gal_\Q \to \GL_2(\Z_\l)$ denotes the representation associated to the $\l$-adic Tate module $T_\l E$. The proof is a rather direct consequence of a theorem due to Helm--Voloch \cite{helmFiniteDescentObstruction2011}, based on their ingenious application of Serre's Modularity Conjecture, proven by Khare--Wintenberger \cite{khareSerresModularityConjecture2009}, and the proven instances of the Fontaine--Mazur Conjecture including the residually reducible case \cite{panFontaineMazurConjectureResidually2021} for $\l\geq 5$. Assuming announced results, one can weaken the condition (iii) to include $\l=2,3$, see \cref{rem:announcedfm}. The dependence on modularity theorems is one reason why our results are restricted to $\Q$.

The proof then proceeds by analysing almost adelic sections $s \in  \mathscr{S}^{\aadelic}_{\pi_1(\Ell_\Q/\Q)}$ using the elliptic curve $E/\Q$ satisfying $\rho_{s,\l} \iso \rho_{E,\l}$ for all primes $\l$. Here we prove the following. When $E$ has potential good reduction, we prove that $s$ is in fact adelic, see \cref{lem:potentialgoodreduction}. When $E$ does not have potential good reduction, $E_{\overline{\Q}}$ does not have CM and we must have $j(E)\neq 0$. Under the additional assumption that $\overline{\rho}_{s,2}$ is trivial, we obtain the following.
\begin{prop*}[See \cref{prop:adelicj}]
	Let $s \in \mathscr{S}^\Sel_{\pi_1(\Ell_\Q/\Q)}$ be a Selmer section with $\overline{\rho}_{s,2}=1$. Suppose there is an elliptic curve $E/\Q$ with no geometric CM such that $\rho_{s,\l} \iso \rho_{E,\l}$ for all $\l$. Then $\underline{x}(j(s))  \in  (\P^1_\Q\setminus 0)(\A_\Q)_\bullet \subset  \P^1(\A_\Q)_\bullet$
\end{prop*}
Since the Tate conjecture for elliptic curves over $\Q_p$ fails, we resort to the Tate conjecture over finite fields. The condition $\overline{\rho}_{s,2}=1$ is needed to avoid elliptic curves with supersingular reduction with $j$-invariant zero, see \cref{lem:ordinaryjzero}. The success of this argument appears to rely on a coincidence, posing a further obstacle to extending our results beyond $\Q$.

A Selmer section $s \in \mathscr{S}^\mathrm{Sel}_{\pi_1(U_0/\Q)}$ induces a section $i(s) \in \mathscr{S}^\mathrm{Sel}_{\pi_1(\P^1_\Q \setminus \{0,1,\infty\}/\Q)}$. When the representation $\rho_{s,\l}= \rho_{i(s),\l}$ is irreducible and unramified outside finitely many primes for some $\l\geq 5$, we obtain an elliptic curve $E$ with $\rho_{s,\l}\iso \rho_{E,\l}$ for all $\l$. If $E_{\overline{\Q}}$ has CM, $E$ has potential good reduction and we conclude that $i(s)$ is adelic. When $E_{\overline{\Q}}$ has no CM, we exploit our control of $j_\Leg(\underline{x}(s))$, which implies that under the open immersion  
\[          U_0 \hookrightarrow \P^1_\Q \setminus j_\Leg^{-1}(0)\]
the section $s$ becomes adelic. The curve $\P^1_\Q \setminus j_\Leg^{-1}(0)$ is a norm-one torus associated to an imaginary quadratic extension, see \cref{lem:torus}. Then two results due to Stix \cite[Propositions 2 and 3]{stixBirationalSectionConjecture2015} imply that $s$ is geometric in both cases.
\subsection*{Related work}
The idea to approach the birational section conjecture using Galois representations attached to the Legendre family of elliptic curves is clearly inspired by Hoshi \cite{hoshiConditionalResultsBirational2014}  and Stix \cite{stixBirationalSectionConjecture2015}. We note that over $\Q$, Theorem A provides a strengthening of  \cite[Theorem B]{hoshiConditionalResultsBirational2014}, by essentially removing condition (4-i). Furthermore, an unpublished version of \cite{stixBirationalSectionConjecture2015} contained a statement closely resembling Theorem B (see \cite[Theorem 32]{stixBirationalSectionConjecture2012}) and, although the proof given there contained a gap, some of its arguments inspired aspects of our proof.
\subsection*{Outline}
In \cref{sec:SCforDMcurves}, we recall how DM-curves fit into the section conjecture and generalize certain notions, including adelic sections to this setting. In particular, we introduce the notion of almost adelic sections. In \cref{sec:scforell}, we specialize to the moduli stack of elliptic curves $\Ell$  and study Galois representations associated to sections of $\Ell$ over finite extensions of $\Q$ and $\Q_p$. Then \cref{sec:proofofthmC} presents the proof of Theorem C. In \cref{sec:consequencesforbsc}, we deduce Theorems A and B from Theorem C. 

\subsection*{Acknowledgments}
I would like to thank Jakob Stix for encouraging me to close the gap in the proof of \cite[Theorem 32]{stixBirationalSectionConjecture2012} and for many fruitful discussions. I also thank Giulio Bresciani, Magnus Carlson and Ruth Wild for helpful conversations related to this work. I would also like to thank Davide Lombardo for explaining \cref{lem:nosupersingularandnocm} to me. 

This project was funded by Deutsche
Forschungsgemeinschaft (DFG, German Research Foundation) through the Collaborative Research
Centre TRR 326 \textit{Geometry and Arithmetic of Uniformized Structures} - Project-ID 444845124.
\subsection*{AI disclosure.}
ChatGPT 6 was used during the drafting process to locate references and to improve the clarity and readability of the exposition. The article was written by the author, and the original mathematical results and proofs are due to the author, who takes full responsibility for the correctness of the content.
\subsection*{Notation}
The letter $k$ will denote a field of characteristic zero with algebraic closure $\bar{k}$.  Curves over $k$ are always assumed to be smooth, separated and geometrically connected, but not necessarily proper. For a DM-stack $\U$ and a geometric point $\bar{x} \in \U$, we denote by $\pi_1(\U,\bar{x})$ the \'etale fundamental group, see \cite{noohiFundamentalGroupsAlgebraic2004} for a definition for stacks. When the choice of a base-point is of no consequence, we simply write $\pi_1(\U)=\pi_1(\U,\bar{x})$. For a stack $\U$ over $k$, we write $\overline{\U}$ for the base-change $\U_{\bar{k}}$.  
\section{The section conjecture for DM-curves}\label{sec:SCforDMcurves}
Building on Bresciani's work
\cite{brescianiImplicationsGrothendiecksAnabelian2021}, one can extend the formalism of the section conjecture to certain
Deligne--Mumford stacks, including the moduli stack of elliptic
curves, see \cite[Section 3]{steklovFermatsLastTheorem2026}.
For the convenience of the reader, we briefly recall this framework.

A \textbf{DM-curve} over a field $k$ of characteristic zero is a smooth, 
separated, geometrically connected Deligne--Mumford stack 
$\U/k$ of dimension one. Its coarse moduli space 
$j\colon \U\to U$ is a smooth, geometrically connected curve 
over $k$.

As in the case of curves, we have a short exact sequence of \'etale fundamental groups
\[
\pi_1(\U/k)\colon\quad
1\to\pi_1(\overline{\U})\to\pi_1(\U)
\to\Gal_k\to 1,
\]
where $\overline{\U}=\U_{\bar{k}}$. We denote the set of 
sections up to $\pi_1(\overline{\U})$-conjugacy by 
$\mathscr{S}_{\pi_1(\U/k)}$. Every $k$-rational point 
$x\in\U(k)$ induces a section 
$s_x\in\mathscr{S}_{\pi_1(\U/k)}$ depending only on the 
isomorphism class of $x$.

Let $U\subset X$ be the smooth completion of the coarse 
moduli space with boundary $Y=X\setminus U$. For each 
$y\in Y(k)$, we define the punctured neighborhood
\[
\U_y:=\U\times_X\spec(\mathcal{O}_{X,y}^{h}).
\]
The morphisms $\U_y\to\U$ induce maps on sections which, 
together with the sections arising from rational points, 
give rise to the non-abelian Kummer map
\[
\pi_0(\U(k))
\sqcup
\bigsqcup_{y\in Y(k)}\mathscr{S}_{\pi_1(\U_y/k)}
\longrightarrow
\mathscr{S}_{\pi_1(\U/k)},
\]
where $\pi_0(\U(k))$ denotes the set of isomorphism classes 
of objects in $\U(k)$. A section 
$s\in\mathscr{S}_{\pi_1(\U/k)}$ is called \emph{rational} 
if it arises from a rational point $x\in\U(k)$ and 
\emph{cuspidal} if it arises from a section of 
$\pi_1(\U_y/k)$ for some $y\in Y(k)$. We call a section 
\emph{geometric} if it is rational or cuspidal, i.e., if 
it lies in the image of the non-abelian Kummer map.

Unlike rational points of curves, rational points of 
DM-curves may have non-trivial automorphisms. It is therefore 
natural to refine the Kummer map to the level of groupoids.
The groupoid of sections, with morphisms given by conjugation 
by elements of $\pi_1(\overline{\U})$, is equivalent 
to the groupoid $\Pi_{\U/k}(k)$ of $k$-rational points of 
the \'etale fundamental gerbe, \cite[Proposition 9.3]{borneNoriFundamentalGerbe2014}. In terms of fundamental gerbes, 
the Kummer map lifts to a functor
\[
\kappa_{\U/k}\colon
\U(k)
\sqcup
\bigsqcup_{y\in Y(k)}\Pi_{\U_y/k}(k)
\longrightarrow
\Pi_{\U/k}(k).
\]
 We call $\U/k$ \emph{hyperbolic} if it admits a 
finite \'etale cover by a hyperbolic curve. The stacky section conjecture predicts that $\kappa_{\U/k}$ 
is an equivalence of groupoids for hyperbolic DM-curves over 
finitely generated extensions $k/\Q$ and the classical section 
conjecture implies its stacky analogue, see \cite[Theorem 7.2]{brescianiImplicationsGrothendiecksAnabelian2021}, \cite[Theorem 3.6]{steklovFermatsLastTheorem2026}.

Extending Bresciani's arguments 
\cite{brescianiImplicationsGrothendiecksAnabelian2021} yields the fully faithful part of the conjecture for hyperbolic DM-curves over sub-$p$-adic fields
\cite[Theorem 3.15]{steklovFermatsLastTheorem2026}, in particular over number 
fields and finite extensions of $\Q_p$. Thus, over such fields, 
rational and cuspidal sections are disjoint, the non-abelian 
Kummer map is injective, and the automorphism groups of 
rational points are recovered from their associated sections.

Finally, in characteristic zero, the \'etale fundamental gerbe 
commutes with base change along arbitrary field extensions 
$k'/k$ by \cite[Proposition A.23]{brescianiImplicationsGrothendiecksAnabelian2021}. 
In particular, for any DM-curve $\U/k$, we obtain a natural 
base-change map
\[
\mathscr{S}_{\pi_1(\U/k)}
\longrightarrow
\mathscr{S}_{\pi_1(\U_{k'}/k')},\quad s\longmapsto s_{k'}.
\]

\subsection{Selmer sections and finite descent obstruction}
We now specialize to the case where $k$ is a number field.
\begin{defi}[{\cite[Definition 3.17]{steklovFermatsLastTheorem2026}}]
	Let $\U/k$ be a hyperbolic DM-curve over a number field.
	A section $s\in\mathscr{S}_{\pi_1(\U/k)}$ is called 
	\emph{Selmer} if its base change
	$s_v:=s_{k_v}\in\mathscr{S}_{\pi_1(\U_{k_v}/k_v)}$ is geometric 
	for every place $v$ of $k$. We denote the subset of Selmer 
	sections by $\mathscr{S}_{\pi_1(\U/k)}^\mathrm{Sel}\subset \mathscr{S}_{\pi_1(\U/k)}$.
\end{defi}

Let $X/k$ be a curve and let $X(\A_k)_\bullet$ denote the modified set of adelic 
points of $X$, where at each infinite place $v$ the set 
$X(k_v)$ is replaced by its set of connected components 
$\pi_0(X(k_v))$. For a hyperbolic curve $V/k$ with smooth completion $V\subset X$, the local components of a Selmer section 
$s\in\mathscr{S}_{\pi_1(V/k)}^\mathrm{Sel}$ determine a 
unique adelic point 
$\underline{x}(s)=(x_v)_v\in X(\A_k)_\bullet$. Moreover, \cite[Theorem 11]{harariDescentObstructionFundamental2012} implies that the image of $\underline{x}(s)$ is contained in the finite descent obstruction $X(\A_k)_\bullet^{\fcov}\subset X(\A_k)_\bullet$.
Thus, we obtain a map
\[
\underline{x}\colon 
\mathscr{S}_{\pi_1(V/k)}^\mathrm{Sel}
\longrightarrow
X(\A_k)_\bullet^{\fcov}.
\] 
We extend this construction to the case of hyperbolic DM-curves $\U/k$. We lack a canonical compactification of $\U$, so we instead work with the compactification $U\subset X$ of the coarse moduli space $j\colon \U \to U$.

 Let  $s\in \mathscr{S}_{\pi_1(\U/k)}^\mathrm{Sel}$ be a Selmer section and $f \colon V\to \U$ a curve-neighborhood with lift $\tilde{s} \in  \mathscr{S}_{\pi_1(V/k)}^\mathrm{Sel}$ and smooth completion $V\subset Y$. Then $\tilde{s}$ determines an adelic point $\underline{x}(\tilde{s}) \in  Y(\A_k)_\bullet^{\fcov}$. The finite morphism $j\circ f \colon  V\to U$ extends to a morphism of smooth completions $j\circ f\colon Y\to X$ and we define
\[ \underline{x}(j(s)) :=  (j\circ f)(\underline{x}(\tilde{s}))\in X(\A_k)^\fcov_\bullet,\]
where we used the functoriality of the finite descent obstruction \cite[Proposition 5.9]{stollFiniteDescentObstructions2007}
This construction is independent of the choice of $f$ and defines a map 
\[
\underline{x}\colon 
\mathscr{S}_{\pi_1(\U/k)}^\mathrm{Sel}
\longrightarrow
 X(\A_k)^\fcov_\bullet,
\] 
which agrees with the previous definition when $\U=U$ is a curve. For a finite prime $v$ of $k$, the base change $s_v=s_{k_v}$ of a Selmer section $s \in\mathscr{S}_{\pi_1(\U/k)}^\mathrm{Sel}$  is either rational or cuspidal. If $s_v$ is rational, $s_v$ is associated with a point $x_v \in \U(k_v)$ that is unique up to isomorphism. When $s_v$ is cuspidal, then $s_v$ belongs to a packet of cuspidal sections associated to a unique $k_v$-rational cusp $y_v \in (X\setminus U)(k_v)$. The $v$-component of $\underline{x}(j(s))$ then satisfies
\[ \underline{x}(j(s))_v= j(x_v) \quad \text{resp.} \quad \underline{x}(j(s))_v = y_v. \]
\subsection{Almost adelic sections}
	Let $\U/k$ be a hyperbolic DM-curve over a number field with coarse moduli space $j\colon \U \to U$ and smooth completion $U\subset X$.
\begin{defi}
	Let $s \in \mathscr{S}_{\pi_1(\mathcal{U}/k)}$ be a Selmer section.
	\be 
	\item We call $s$ \textbf{almost adelic} there is a finite set of finite primes $\Sigma$ of $k$ and a smooth, separated, finite type model $\mathfrak{U}/\o_{k,\Sigma}$ of $\mathcal{U}/k$ such that for 
	all finite primes $v\notin \Sigma$, the local section $s_v=s_{k_v}$ is rational and associated to a point $x_v \in  \mathfrak{U}(\o_{k_v}) \subset \mathcal{U}(k_v)$.
	\item We say that $s$ is \textbf{adelic} if $s$ is almost adelic and  the local section $s_v$ is rational for all finite primes $v$.
	\ee 
	The corresponding sets of sections are denoted as 
	\[    \mathscr{S}^{\adelic}_{\pi_1(\mathcal{U}/k)}\subset \mathscr{S}^{\aadelic}_{\pi_1(\mathcal{U}/k)}\subset \mathscr{S}^{\mathrm{Sel}}_{\pi_1(\mathcal{U}/k)}.  \]	
\end{defi}

\begin{defi}
	Let $U$ be a curve over a number field $k$ with smooth completion $U\subset X$. The set of \textbf{almost adelic points} $U(\A_k)^{\mathrm{a.}}_\bullet \subset  X(\A_k)_\bullet$ consists of adelic points $(x_v)_v \in   X(\A_k)_\bullet$ such that there is a finite set $\Sigma$ of finite primes of $k$ and a smooth, separated, finite type model $\mathscr{U}/\o_{k,\Sigma}$ such that
	\[x_v \in \mathscr{U}(\o_{k_v})\subset U(k_v)   \]
	for all finite primes $v \notin \Sigma$.
\end{defi}
By abuse of notation, we will identify $U(\A_k)_\bullet$ with its image in $X(\A_k)_\bullet$ for subschemes $U\subset X$, even though the injectivity of $U(\A_k)_\bullet\to X(\A_k)_\bullet$ may fail at the infinite primes. We recall the following theorem of Stoll.
\begin{thm}[Stoll, {\cite[Theorem 8.2]{stollFiniteDescentObstructions2007}} ]\label{thm:stoll}
	Let $X$ be a proper curve over a number field $k$ of genus at least $1$, and let $Z\subset X$ be a finite subscheme. Then  
	\[ Z(\A_k)_\bullet \cap X(\A_k)_\bullet^\fcov = Z(k).\]
	
\end{thm}
Let $f\colon V\to U$ be a morphism of curves over a number field $k$, with extension to smooth completions $f\colon Y \to X$, which induces a map 
\[f\colon Y(\A_k)_\bullet \to  X(\A_k)_\bullet, \]
satisfying $f(Y(\A_k)^\fcov_\bullet)\subset  X(\A_k)^\fcov_\bullet$, see \cite[Proposition 5.9]{stollFiniteDescentObstructions2007}.

\begin{lem}\label{lem:almostadelicpointspreimage}
	We have
\[f(V(\A_k)_\bullet) \subset U(\A_k)_\bullet \quad \text{and} \quad  f(V(\A_k)^{\mathrm{a.}}_\bullet)\subset U(\A_k)^{\mathrm{a.}}_\bullet.\]
Suppose $f\colon V\to U$ is finite. Then 
\[f^{-1}(U(\A_k)_\bullet) = V(\A_k)_\bullet \quad \text{and} \quad f^{-1}(U(\A_k)^{\mathrm{a.}}_\bullet)= V(\A_k)^{\mathrm{a.}}_\bullet. \]
If additionally the smooth completion $V\subset Y$ has genus at least $1$, then 
\[f^{-1}(X(k)) \cap Y(\A_k)^\fcov_\bullet =Y(k).\]

\end{lem}
\bp 
Since $f\colon Y\to X$ restricts to a map $f\colon V\to U$, it is then clear that 
\[f(V(\A_k)_\bullet) \subset U(\A_k)_\bullet \quad \text{and} \quad  f(V(\A_k)^{\mathrm{a.}}_\bullet)\subset U(\A_k)^{\mathrm{a.}}_\bullet.\]
Assume now that $f\colon V\to U$ is finite. Then the inclusions \[f^{-1}(U(\A_k)_\bullet) \subset V(\A_k)_\bullet\quad  \text{and} \quad f^{-1}(U(\A_k)^{\mathrm{a.}}_\bullet)\subset  V(\A_k)^{\mathrm{a.}}_\bullet \]
are an immediate consequence of spreading out and the valuative criterion of properness applied to $f$. It remains to prove that 
\[ f^{-1}(X(k)) \cap Y(\A_k)^\fcov_\bullet \subset Y(k), \]
when the genus of $Y$ is at least $1$. Let $y  \in  Y(\A_k)^\fcov_\bullet $ be an adelic point such that the image $x:=f(y) \in X(k)$ is $k$-rational. Let $Z\subset Y$ denote the fiber over $x$, which is a finite subscheme of $Y$.  By \cref{thm:stoll}, we have
\[ y \in Z(\A_k)_\bullet \cap Y(\A_k)^\fcov_\bullet =Z(k) \subset Y(k).\qedhere\] 
\ep 
We can describe (almost) adelic sections in terms of the associated adelic point $\underline{x}(j(s))$.
 
\begin{prop}\label{prop:adelicpointbehavioursections}
	Let $s\in  \mathscr{S}^\Sel_{\pi_1(\U/k)}$ be a Selmer section with adelic point $\underline{x}(j(s)) \in X(\A_k)^\fcov_\bullet$.  
	\be 
	\item $s$ is almost adelic if and only if $\underline{x}(j(s)) \in U(\A_k)^{\mathrm{a.}}_\bullet \subset X(\A_k)_\bullet$.
	\item  $s$ is adelic if and only if $\underline{x}(j(s)) \in U(\A_k)_\bullet \subset X(\A_k)_\bullet$.
	\item  $s$ is geometric if and only if $\underline{x}(j(s)) \in X(k)\subset X(\A_k)_\bullet$.
	\ee 
\end{prop}
\bp
We only prove the “if” implication, as the converse is clear. When $\U=U$ is a hyperbolic curve, (1) and (2) are immediate and (3) is \cite[Lemma 3.18]{steklovFermatsLastTheorem2026}.  Let $f\colon V\to \U$ be a curve-neighborhood of $s$ with lift $\tilde{s} \in  \mathscr{S}_{\pi_1(V/k)}^\mathrm{Sel}$ and smooth completion $V\subset Y$ of genus at least 1. The finite map $j\circ f\colon V \to U$ extends to a finite map of smooth completions $h=j \circ f\colon Y\to X$. After applying \cref{lem:almostadelicpointspreimage} to $j\circ f$, we find that if $\underline{x}(j(s))$ is (almost) adelic (resp.) $k$-rational, then so is $\underline{x}(\tilde{s})$. Since $V$ is a curve, we conclude that $\tilde{s}$ is (almost) adelic (resp. geometric) and hence the same holds for $s=f(\tilde{s})$.
\ep 
\begin{cor}\label{cor:geometricopenimmersion}
	Let $\U/k$ be a hyperbolic DM-curve,  $i\colon \V \hookrightarrow \U$ a dense open and $s \in \mathscr{S}^\Sel_{\pi_1(\V/k)}$ a Selmer section with induced section $i(s) \in  \mathscr{S}^\Sel_{\pi_1(\U/k)}$. Then $s$ is geometric if and only if $i(s)$ is geometric.
\end{cor}
\bp 
Let $j_\V \colon \V \to V$ and $j_\U \colon \U \to U$ be the coarse moduli spaces. The open immersion $i \colon \V \hookrightarrow \U$ induces an open immersion $i \colon V \hookrightarrow U$, which is compatible with $j_\V $ and $j_\U$. In particular, $V\subset U$ have a common smooth completion $X$. In particular, the sections $s$ and $i(s)$ define the same adelic point
\[     x:= \underline{x}(j_\U(i(s)))=i(  \underline{x}(j_\V(s)))=  \underline{x}(j_\V(s))  \in X(\A_k)_\bullet.\]
Thus both sections are geometric if and only if $x\in X(k)$, by  \cref{prop:adelicpointbehavioursections}.
\ep 
A not necessarily representable morphism of DM-curves is called \textbf{finite} it is proper and quasi-finite. The coarse moduli space $j\colon \U \to U$ of a DM-curve is finite, see \cite[Lemma 2.3]{steklovFermatsLastTheorem2026}.
\begin{lem}\label{lem:sectionfinitemorphism}
	Let $f\colon \V \to \U$ be a finite morphism of hyperbolic DM-curves over $k$, let $s\in  \mathscr{S}^\Sel_{\pi_1(\V/k)}$ be a Selmer section with induced section  $f(s) \in  \mathscr{S}^\Sel_{\pi_1(\U/k)}$. Then $s$ is almost adelic (resp. adelic, resp. geometric) if and only if $f(s)$ is.
\end{lem}
\bp 
Let $j_\V \colon \V \to V$ and $j_\U \colon \U \to U$ be the coarse moduli spaces with smooth completions $V \subset Y$ and $U\subset X$. Then $f\colon \V \to \U$ induces a finite map of curves $f_c\colon V\to U$, such that 
\[ j_\U \circ f = f_c \circ j_\V.\]
After passing to a neighborhood of $s$, we may further assume that $Y$ has genus at least $1$. Writing $t=f(s)$, we have
\[ f_c(\underline{x}(j_\V(s)))  =\underline{x}(j(t))\in  X(\A_k)^\fcov_\bullet. \] Then the assertion follows immediately from \cref{prop:adelicpointbehavioursections} and \cref{lem:almostadelicpointspreimage}.
\ep 
By \cref{prop:adelicpointbehavioursections}, our notion of adelic sections agrees with \cite[page 244, 2.2.2]{stixBirationalSectionConjecture2015} in the case of curves.

\begin{thm}[Stix,  {\cite[Propositions 2 and 3]{stixBirationalSectionConjecture2015}}]\label{thm:Stix}
	Let $V/k$ be a hyperbolic curve and $s \in  \mathscr{S}^\Sel_{\pi_1(V/k)}$ a Selmer section. Let $T/k$ be a curve with smooth completion $T\subset Y$ and $f\colon V \to T$  a non-constant $k$-morphism such that 
	\[ 	   f(\underline{x}(s)) \in T(\A_k)_\bullet \subset Y(\A_k)_\bullet. \]
	Assume that one of the following holds.
	\begin{itemize}
		\item The number field $k$ is either $\Q$ or imaginary quadratic,  and $T =\G_m$.
		\item The number field $k$ is totally real and $T$ is a norm-one torus
		\[T= \ker(N\colon \mathrm{Res}_{k'/k}\G_m \to \G_m),\]
		for some totally imaginary quadratic extension $k'/k$.
	\end{itemize}
	
	Then $s$ is geometric.
\end{thm}
\bp 
Let $V\subset X$ be the smooth completion. After passing to a neighborhood of $s$, we may assume that $X$ has genus at least 1. The induced section $t:=f(s) \in \mathscr{S}^{\adelic}_{\pi_1(T/k)}$ is adelic. In both cases \cite[Propositions 2 and 3]{stixBirationalSectionConjecture2015} implies that $\mathscr{S}^{\adelic}_{\pi_1(T/k)}=T(k)$, hence $t$ is induced by a unique rational point 
\[ f(\underline{x}(s))=\underline{x}(t)=:x \in T(k) \subset Y(k)\subset Y(\A_k)_\bullet.\]
Since $f$ is non-constant, the extension $f\colon X\to Y$ is finite. By \cref{lem:almostadelicpointspreimage}, we find that 
\[ \underline{x}(s) \in f^{-1}(Y(k))\cap X(\A_k)_\bullet^\fcov= X(k). \] 
 We conclude that $s$ is geometric using \cref{prop:adelicpointbehavioursections} (3).
\ep 
\section{Selmer sections of the moduli stack of elliptic curves}\label{sec:scforell}
In \cite[Section 4]{steklovFermatsLastTheorem2026}, we studied the moduli stack of elliptic curves in the context of the section conjecture. We give a summary of the relevant results.

Let $\Ell_k$ be the moduli stack of elliptic curves over a 
field $k$ of characteristic zero. It is a hyperbolic DM-curve 
whose coarse moduli space is given by the $j$-invariant
\[
j\colon \Ell_k\to\mathbb{A}^1_k, \]
see \cite[Proposition 4.1]{steklovFermatsLastTheorem2026}.
In particular, $\Ell$ has precisely one cusp $\infty\in\mathbb{P}^1(k)$. Using the Tate curve over 
$k((q))$, we identify the packet of cuspidal sections associated to $\infty$ as
\[
\mathscr{S}_{\pi_1(\Ell_{k,\infty}/k)} \lisim 
\H^1(k,\widehat{\Z}(1))\times \H^1(k,\{\pm 1\}),
\quad s\longmapsto (q(s),\epsilon_s),
\]
where $q(s)$ is the $q$-parameter and $\epsilon_s$ is the 
quadratic character associated to $s$, see \cite[Proposition 4.5]{steklovFermatsLastTheorem2026}.

\subsection{Galois representations}

We briefly recall how to attach Galois representations to 
sections of $\pi_1(\Ell_k/k)$, referring to 
\cite[Section 4.3]{steklovFermatsLastTheorem2026} for details. The Tate module of the universal elliptic curve defines 
a monodromy representation
\[
\rho\colon \pi_1(\Ell_k)\longrightarrow \GL_2(\widehat{\Z}).
\]
For an integer $N\geq 1$ and a prime $\l$, we denote by
\[
\overline{\rho}_N\colon \pi_1(\Ell_k)\to\GL_2(\Z/N\Z),
\qquad
\rho_\l\colon \pi_1(\Ell_k)\to\GL_2(\Z_\l)
\]
its reduction modulo $N$ and its $\l$-adic component, 
respectively. Similarly, we denote by $\overline{\chi}_N$ 
and $\chi_\l$ the reduction modulo $N$ and the $\l$-adic 
component of the cyclotomic character
\[
\chi\colon \Gal_k\to\widehat{\Z}^{\times}.
\]
Due to the Weil pairing, we have
$\det\rho=\chi\circ\pi_1(\pr)$, where 
$\pr\colon\Ell_k\to\spec(k)$ is the structure morphism.

To every section $s\in\mathscr{S}_{\pi_1(\Ell_k/k)}$ we 
associate, up to conjugacy, the Galois representations
\[
\rho_s:=\rho\circ s,\qquad
\overline{\rho}_{s,N}:=\overline{\rho}_N\circ s,\qquad
\rho_{s,\l}:=\rho_\l\circ s,
\]
whose determinants are given by
\[
\det\rho_s=\chi,\qquad
\det\overline{\rho}_{s,N}=\overline{\chi}_N,\qquad
\det\rho_{s,\l}=\chi_\l.
\]
By abuse of notation, we will often identify Galois representations with their underlying Galois modules.

 If $s$ is rational, associated to an elliptic curve $E/k$, 
then $\rho_s$ is the Galois representation $\rho_E$ on the integral 
Tate module $TE$. Similarly we write $\rho_{E,\l}$ and $\overline{\rho}_{E,N}$ for the representations associated to $T_\l E$ and $E[N]$. 
\begin{prop}[{\cite[Proposition 4.8]{steklovFermatsLastTheorem2026}}]\label{prop:structureofrepofcusp}
Let $s \in \mathscr{S}_{\pi_1(\Ell_{k,\infty}/k)}$ corresponding to 
$(q(s),\epsilon_s)$. Then $\rho_{s}$ fits into an extension of $\Gal_k$-representations
\[
0\to\widehat{\Z}(1)\otimes\epsilon_s
\to\rho_{s}
\to\widehat{\Z}\otimes \epsilon_s
\to 0,
\]
whose extension class is described by $q(s) \in H^1(k,\widehat{\Z}(1))$.
\end{prop}

When $K$ is a finite extension of $\Q_p$, the Galois representations $\rho_{s,\l}$ of geometric sections $s\in\mathscr{S}_{\pi_1(\Ell_K/K)}$  have the following properties.
\begin{lem}\label{lem:localpropertiesgaloisrep}
	Let $K/\Q_p$ be a finite extension, $s \in \mathscr{S}_{\pi_1(\Ell_K/K)}$ a geometric section and let $\l$ be a prime. 
	\be 
	\item If $\l\neq p$ and  $\rho_{s,\l}\otimes \Q_\l$ is unramified, then the trace of Frobenius 
	\[\tr(\Frob_\F \mid \rho_{s,\l}\otimes \Q_\l) \in \Z\]
	is an integer.
	\item If $\l=p$, then $\rho_{s,p}\otimes \Q_p$ is de Rham with distinct Hodge-Tate weights $\{-1,0\}$.
	\ee  
\end{lem}
\bp
Let $\F$ be the residue field of $K$ with $q= \# \F$. 

Case 1: $s$ is rational, associated to an elliptic curve $E/K$. Then $\rho_{s,\l}\otimes \Q_\l$ is the representation associated to the Tate module $V_\l E$. If $\l\neq p$ and $V_\l E$ is unramified, then $E$ has good reduction and the trace of Frobenius is 
\[ q+1 - \# \widetilde{E}(\F) \in \Z.\]
If $\l=p$, then the assertion follows from the $p$-adic de Rham comparison theorem \cite{faltingsCrystallineCohomologyPadic1988}. 

Case 2:  $s$ is cuspidal with associated quadratic character $\epsilon_s\colon \Gal_K \to \{\pm 1\}$. By \cref{prop:structureofrepofcusp}, the representation  $\rho_{s,\l}\otimes \Q_\l$ fits into an extension 
\[0 \to \Q_\l(1)\otimes \epsilon_s \to \rho_{s,\l}\otimes \Q_\l\to \Q_\l \otimes \epsilon_s\to 0. \]
Assume that $\l\neq p$ and $\rho_{s,\l}\otimes \Q_\l$ is unramified. We may compute the trace of Frobenius on the semisimplification, which is given by 
\[(\rho_{s,\l}\otimes \Q_\l)^\ss= (\Q_\l(1)\otimes\epsilon_s)\oplus (\Q_\l\otimes\epsilon_s). \]
In particular, $\epsilon_s$ is unramified and we have
\[	\tr(\Frob_\F \mid \rho_{s,\l}\otimes \Q_\l)= q \cdot \epsilon_s(\Frob_\F) +  \epsilon_s(\Frob_\F)= \pm (q+1) \in \Z.\] 
Assume that $\l=p$. To prove that $\rho_{s,p}\otimes \Q_p$ is de Rham and compute its Hodge-Tate weights, we are free to replace $K$ with a finite extension, see \cite[Proposition 6.3.8]{brinonCMISUMMERSCHOOL}. Hence, we may assume that $\epsilon_s=1$.  Then $\rho_{s,p}\otimes \Q_p$ is an extension of $\Q_p$ by $\Q_p(1)$. Any extension of $\Q_p$ by $\Q_p(1)$ is de Rham, see \cite[Example 6.3.]{brinonCMISUMMERSCHOOL}. Thus, the extension splits after tensoring with $\C_p$ and the Hodge-Tate weights are $\{-1,0\}$
\ep 
\begin{rem}
We use the convention that $\Q_p(1)$ has Hodge-Tate weight $-1$ and $\Frob_\F$ is the arithmetic Frobenius.
\end{rem}

\subsection{Characterizing almost adelic sections via Galois representations}
Let $k$ be a number field. As an immediate consequence of the fact that $\Ell_\Q$ extends to a smooth DM-stack $\Ell_\Z$  over $\Z$, we obtain the following description of almost adelic sections.
\begin{lem}\label{lem:almostadelicintermsofmoduli}
	Let $s\in \mathscr{S}^\Sel_{\pi_1(\Ell_k/k)}$ be a Selmer section. Then $s$ is almost adelic if and only if for all but finitely many finite primes $v$, the section $s_v$ is induced by an elliptic curve $E_v/k_v$ with good reduction.
\end{lem}

\begin{lem}\label{lem:notpotentialgood}
	Let $E$ be an elliptic curve over a finite extension $K/\Q_p$. Suppose there is a prime $\l$ and a quadratic character $\epsilon \colon \Gal_K\to \{\pm 1\}$ such that $V_\l E$ fits into an exact sequence 
	\[0\to \Q_\l(1)\otimes \epsilon\to V_\l E \to \Q_\l\otimes \epsilon \to 0.\]
	Then $E$ does not have potential good reduction.
\end{lem}
\bp 
Assume otherwise. After replacing $K$ with a finite extension, we may assume that $E$ has good reduction over $K$ and $\epsilon =1$. Let $\F$ be the residue field of $K$ with cardinality $q$ and $\widetilde{E}/\F$ be the reduction of $E$.

 If $\l \neq p$, we compute the trace of Frobenius on $V_\l E$ and obtain
\[ q+1 - \# \widetilde{E}(\F)=\tr(\Frob_\F \mid (V_\l E)^\ss)= \tr(\Frob_\F \mid \Q_\l(1)\oplus \Q_\l)= q+1,  \]
which contradicts the fact that $0 \in  \widetilde{E}(\F)$. 

If $\l=p$, then $V_pE$ is crystalline, by the crystalline comparison theorem \cite{faltingsCrystallineCohomologyPadic1988}. Then the same argument applies, using instead the trace of Frobenius on $D_{\mathrm{cris}}(V_pE)$, see \cite{katzConsequencesRiemannHypothesis1974}. 	\ep 

\begin{lem}\label{lem:potentialgoodreduction}
	Let $s \in \mathscr{S}^\Sel_{\pi_1(\Ell_k/k)}$ be a Selmer section. Suppose there is a prime $\l$ and an elliptic curve $E/k$ such that
	\[\rho_{s,\l}\otimes \Q_\l \iso \rho_{E,\l}\otimes \Q_\l. \]
	Then  $s$ is almost adelic. Moreover, if $E/k$ has potentially good reduction, then $s$ is adelic.
\end{lem}
\bp
Let $\Sigma$ be the set of all finite places of $k$. We have $\Sigma =  \Sigma_{\rat}\sqcup\Sigma_{\cusp}$, where  $\Sigma_{\rat}$ (resp. $\Sigma_{\cusp}$) is the set of places $v \in \Sigma$ such that $s_v$ is rational (resp. cuspidal). Let $\Sigma_E\subset \Sigma$ be the finite set of places $v$ such that $E$ does not have potential good reduction at $v$.

For $v \in \Sigma$, we have
\[\rho_{E_{k_v},\l}\otimes \Q_\l\iso \restr{\rho_{E,\l}\otimes \Q_\l}{\Gal_{k_v}}\iso \restr{\rho_{s,\l}\otimes \Q_\l}{\Gal_{k_v}} \iso \rho_{s_v,\l}\otimes \Q_\l. \]
Let $v \in \Sigma_{\rat}$. Then $s_v$ is rational, associated to an elliptic curve $E_v/k_v$. We have 
\[\rho_{E_{k_v},\l}\otimes \Q_\l  \iso \rho_{s_v,\l}\otimes \Q_\l \iso \rho_{E_v,\l}\otimes \Q_\l.        \]
Therefore $E_v$ and $E_{k_v}$ have the same reduction type. Since $E/k$ has good reduction outside finitely many places, we conclude that $E_v$ has good reduction for all but finitely many $v \in \Sigma_{\rat}$. 

Let $v \in \Sigma_{\cusp}$. Then $s_v$ is cuspidal and we have 
\[\rho_{E_{k_v},\l}\otimes \Q_\l \iso \rho_{s_v,\l}\otimes \Q_\l \iso \begin{pmatrix}
	\chi_\l & \ast \\
	0 & 1 
\end{pmatrix} \otimes \epsilon_{s_v},\]
by \cref{prop:structureofrepofcusp}.  Then Lemma \ref{lem:notpotentialgood} implies that $E$ does not have potential good reduction at $v$. We conclude that $\Sigma_{\cusp} \subset \Sigma_E$. In particular, $\Sigma_{\cusp}$ is finite, and therefore $s$ is almost adelic. If additionally $E/k$ has potential good reduction, then $\Sigma_{\cusp}\subset \Sigma_E = \emptyset$, and $s$ is adelic.
\ep 
We recall the following theorem of Helm--Voloch, proved using an ingenious application of Serre's Modularity Conjecture \cite{khareSerresModularityConjecture2009}.
\begin{thm}[Helm--Voloch {\cite[Theorem 5]{helmFiniteDescentObstruction2011}}]\label{thm:helmvoloch}
	Let $ \rho_0 \colon \Gal_\Q \to \GL_2(\widehat{\Z})$ be a homomorphism such that for all but finitely many primes $p$, there is an elliptic curve $E_p/\Q_p$ with good reduction and
	\[ \restr{\rho_0}{\Gal_{\Q_p}} \iso \rho_{E_p}.\]
	Then there is an elliptic curve $E/\Q$ with $\rho_0\iso \rho_{E}$.
\end{thm}
The following gives a characterization of almost adelic sections of $\Ell_\Q$ in terms of their associated Galois representations.
\begin{prop}\label{prop:almostadeliccharacterization}
	Let $s \in \mathscr{S}^\Sel_{\pi_1(\Ell_\Q/\Q)}$ be a Selmer section. The following are equivalent.
\be[label=\textup{(\roman*)}]
	\item The section $s$ is almost adelic.
\item There is an elliptic curve $E/\Q$ such that $\rho_s \iso  \rho_{E}$. 
\item The Galois representation $\rho_{s,\l}\otimes \Q_\l$ is unramified outside finitely many primes and irreducible for some prime $\l\geq 5$.
\ee

\end{prop}
\bp 
Assume (i). By \cref{lem:almostadelicintermsofmoduli}, there is a finite set of finite primes $\Sigma$ such that for all $p \notin \Sigma$, the section $s_p=s_{\Q_p}$ is associated to an elliptic curve with good reduction $E_p/\Q_p$. In particular, we have
\[\restr{\rho_s}{\Gal_{\Q_p}}\iso \rho_{s_p}\iso \rho_{E_p}.\] 
Therefore, we may apply Theorem \ref{thm:helmvoloch}  to $\rho_s$, which implies (ii). 

Assume (ii). Then 
\[\rho_{s,\l}\otimes \Q_\l \iso \rho_{E,\l} \otimes \Q_\l\] is isomorphic to the representation associated to the rational $\l$-adic Tate module $V_\l E$ of some elliptic curve $E/\Q$. It is well-known that $V_\l E$ is unramified outside finitely many primes. By Faltings \cite{faltingsEndlichkeitssatzeFurAbelsche1983}, $V_\l E$ is semisimple $\Gal_\Q$-representation and we have
 \[ \End_{\Gal_\Q}(V_\l E)=\End_\Q(E)\otimes_\Z \Q_\l.\]
 Over $\Q$ we must have $\End_\Q(E)=\Z$, hence
 \[\End_{\Gal_\Q}(V_\l E) = \Q_\l. \]
Therefore $V_\l E$ irreducible, which completes the proof of (iii). 

  Assume (iii). Let $\l\geq 5$ be a prime such that  $\rho_{s,\l}\otimes \Q_\l$ is unramified outside finitely many primes and irreducible. The determinant of $\rho_{s,\l}$ is the cyclotomic character, hence $\rho_{s,\l}\otimes \Q_\l$ is odd. By \cref{lem:localpropertiesgaloisrep} (2), $\rho_{s,\l}\otimes \Q_\l$ is de Rham at $\l$ with distinct Hodge-Tate weights. Therefore, we may apply \cite[Theorem 1.0.4]{panFontaineMazurConjectureResidually2021} and find a weight 2 cuspidal eigenform $f$ such that 
\[  \rho_{f,\mathfrak{q}}\otimes \Q_\l\iso \rho_{s,\l}\otimes \Q_\l,\]
where $\mathfrak{q}$ is a prime above $\l$ of the number field $K_f$ generated by the Fourier coefficients of $f$. The Fourier coefficients of $f$ agree with the traces of Frobenius on 
\[  \rho_{f,\mathfrak{q}}\otimes \Q_\l\iso \rho_{s,\l}\otimes \Q_\l,\]
which are rational by \cref{lem:localpropertiesgaloisrep} (1). Hence  $K_f=\Q$, $\mathfrak{q}= \l$ and the  abelian variety $E_f/\Q$ associated to $f$, well-defined up to isogeny, is an elliptic curve and we have
\[ \rho_{s,\l}\otimes \Q_\l \iso \rho_{f,\l}\otimes \Q_\l \iso \rho_{E_f,\l}\otimes \Q_\l.\] By Lemma \ref{lem:potentialgoodreduction}, the section $s$ is almost adelic. \ep 
\begin{rem}\label{rem:announcedfm}
We note that Zhang \cite{zhangFontaineMazurConjecture$p3$2024} (resp. OpenAI \cite{OAI:Fontaine-Mazur-modularity-at-the-prime-2-October-6-2026}) have announced proofs of the remaining cases $\l=3$ (resp. $\l=2$), of the residually reducible two-dimensional Fontaine-Mazur Conjecture over $\Q$  (with distinct Hodge-Tate weights). Assuming these results, condition (iii) in \cref{prop:almostadeliccharacterization} can be weakened to include the primes $\l=2,3$.
\end{rem}

\subsection{Avoiding $j$ invariant zero}
We say that an elliptic curve $E$ over a field $F$ has \textbf{geometric CM} if $E_{\overline{F}}$ has complex multiplication.
In this subsection, we prove the following proposition.
\begin{prop}\label{prop:adelicj}
	Let $s \in \mathscr{S}^\Sel_{\pi_1(\Ell_\Q/\Q)}$ be a Selmer section with $\overline{\rho}_{s,2}=1$. Suppose there is an elliptic curve $E/\Q$ with no geometric CM such that $\rho_s \iso \rho_E$. Consider the adelic point $\underline{x}(j(s)) \in \P^1(\A_\Q)_\bullet$. Then the following holds.
	\be 
	\item For all primes $p$, we have $\underline{x}(j(s))_p\neq 0 \in \P^1(\Q_p)$.
	\item For all but finitely many primes $p$, we have $\underline{x}(j(s))_p \in \Z_p^\times$.
	\ee  
	In particular, we have $\underline{x}(j(s))  \in  (\P^1_\Q\setminus 0)(\A_\Q)_\bullet \subset  \P^1(\A_\Q)_\bullet$
\end{prop}
We will first recall some lemmas about elliptic curves.
\begin{lem}\label{lem:nosupersingularandnocm}
	Let $E$ be an elliptic curve over a finite extension $K/\Q_p$. Suppose $E$ has neither good supersingular reduction nor geometric CM. 
	\be 
	\item For any finite extension $L/K$ we have 
	\[ \End_{\Gal_L} V_p E = \Q_p\cdot \id.\]
	\item Let $E'/K$ be an elliptic curve with $V_pE' \iso V_pE$. Then $j(E') \notin \{0,1728\}$. 
\ee 
\end{lem}
\bp 
(1) For a finite extension $L/K$ we have
\[ \Q_p \cdot \id \subset \End_{\Gal_K} V_p E \subset  \End_{\Gal_L} V_p E.\]
Therefore, after replacing $E/K$ with $E_L/L $, we may assume that $L=K$ and that $E$ has split multiplicative reduction or good ordinary reduction. In both cases, it suffices to prove that $V_pE$ is a non-split extension of two distinct characters. If $E$ has split multiplicative reduction, then $E\iso E_q$ is a Tate curve for some $q \in K^\times$ with $|q|<1$. Then $V_pE$ fits into a non-split extension 
\[0 \to \Q_p(1)\to V_pE \to \Q_p \to 0\]
classified by $q \in \im(K^\times \to \H^1(K,\Q_p(1)))$.

Suppose that $E$ has good ordinary reduction and let $\mathcal{E}/\o_K$ be the N\'eron model. The connected-\'etale sequence for the  $p$-divisible group $\mathcal{E}[p^\infty]$ yields an extension
\[ 0\to V_p \mathcal{E}[p^\infty]^\circ \to V_pE \to V_p\mathcal{E}[p^\infty]^{\text{\'et}}\to 0. \]
Since $E$ is ordinary, we have 
\[ \dim_{\Q_p} V_p \mathcal{E}[p^\infty]^\circ =  \dim_{\Q_p} V_p \mathcal{E}[p^\infty]^{\text{\'et}}=1.\]
The characters are distinct, since $V_p \mathcal{E}[p^\infty]^{\text{\'et}}$ is unramified, while $V_p \mathcal{E}[p^\infty]^\circ$ is not. Since $E$ has no CM, this extension is non-split by \cite[IV-43, Theorem]{serreAbelianLadicRepresentations1989}. This completes the proof of (1).
 
(2) Let $E'/K$ be an elliptic curve with $V_pE' \iso V_pE$ and let $L/K$ be a finite extension. By (1), we have 
\[ \dim _{\Q_p}\End_{\Gal_{L}}V_pE'=  \dim_{\Q_p}\End_{\Gal_{L}}V_pE = 1,   \]
which implies
\[ \End_{\Gal_{L}}V_pE' =\Q_p \cdot \id.\] 
The image of the canonical map
\[ \Aut_L(E'_L) \hookrightarrow\Aut_{\Gal_{L}}V_pE'= \Q_p^\times\cdot \id. \]
is contained in the automorphisms of $V_pE'$ which are symplectic with respect to the Weil pairing 
\[ V_p E' \times V_pE' \longrightarrow \Q_p(1).\]
Among the scalars $ \Q_p^\times \cdot\id$ these are exactly $\pm\id$, which implies that 
\[ \Aut_L(E'_L) = \{\pm 1\}.\]
Since this holds for any finite extension $L/K$, we conclude that $E'$ does not admit any special automorphisms over $\overline{K}$. Therefore, we have $j(E') \notin \{0,1728\}$.\ep 		

\begin{lem}\label{lem:ordinaryjzero}
	Let $E$ be an elliptic curve over a field of characteristic $p>0$ with $j(E)=0$. Then $E$ is ordinary if and only if $p\equiv 1 \bmod 3$.
\end{lem}
\bp 
\cite[Lemma 6.1]{naskreckiPrimitiveDivisorsElliptic2020} 
\ep 
\begin{lem}\label{lem:potentiallordinary}
	Let $E/\Q_p$ be an elliptic curve with $E(\Q_p)[2] \iso (\Z/2\Z)^2$.
	
	\be 
	\item Assume that $j(E)=0$. Then $E$ has potentially ordinary reduction.
	\item Assume that $p\geq 5$,  $E$ has good reduction and the reduction $\widetilde{E}/\F_p$ satisfies $j(\widetilde{E})=0$. Then $\widetilde{E}$ is ordinary.
	\ee 
\end{lem}
\bp 
(1)	Since $j(E)=0$, we find a Weierstrass equation of the form
\[E/\Q_p\colon y^2=x^3 +a\]
for some $a \in \Q_p^\times$. The non-trivial 2-torsion points in $E[2]$ are exactly the roots of $x^3+a$. By assumption, these are all defined over $\Q_p$, which implies that $\mu_3(\overline{\Q}_p) \subset \Q_p^\times$. Hence $p\equiv 1 \bmod 3$. Moreover, $j(E)=0$ implies that $E$ has potential good reduction. Let $\widetilde{E}/\F$ be the reduction over some finite extension $\F/\F_p$. Then $j(\widetilde{E})=0$ and Lemma \ref{lem:ordinaryjzero} implies that $\widetilde{E}$ is ordinary.

(2) Since $p\geq 5$ and  $j(\widetilde{E})=0$, we find a Weierstrass equation of the form
\[\widetilde{E}/\F_p \colon y^2=x^3 +a\]
for some $a \in \F_p^\times$. Since  $E(\Q_p)[2]\iso (\Z/2\Z)^2$, we have
\[ \widetilde{E}(\F_p)[2]\iso (\Z/2\Z)^2.\] By the same argument as in (1), we conclude that $\mu_3(\overline{\F}_p)\subset \F_p$. Hence $p\equiv 1 \bmod 3$ and Lemma \ref{lem:ordinaryjzero} implies that $\widetilde{E}$ is ordinary.
\ep 
We have the following famous theorem due to Tate.
\begin{thm}[Tate, \cite{tateEndomorphismsAbelianVarieties1966}]\label{thm:Tate}
	Let $A,B$ be abelian varieties over a finite field $\F$ of characteristic $p>0$. For all primes $\l\neq p$, the canonical map
	\[\Hom_\F(A,B)\otimes \Z_\l \lisim \Hom_{\Gal_\F}(T_\l A,T_\l B)\]
	is an isomorphism.
\end{thm}
\begin{lem}\label{lem:ordinaryfinitefield}
	Let $E,E'$ be elliptic curves over a finite field $\F$ of characteristic $p$ such that $T_\l E$ and $T_\l E'$ are isomorphic as $\Gal_\F$-representations for all $\l \neq p$. Suppose that $E$ is ordinary and $j(E) \in \{0,1728\}$. Then $E$ and $E'$ are isomorphic.
\end{lem}
\bp 
By \cref{thm:Tate}, the elliptic curves $E$ and $E'$ are isogenous. Therefore both $E$ and $E'$ are ordinary, their endomorphism rings over $\overline{\F}$ are commutative and hence every endomorphism is defined over $\F$. Since $j(E) \in \{0,1728\}$, we have 
\[\End_\F(E)=\o_F,\]
where $F$ is either $\Q(\zeta_3)$ or $\Q(i)$, and $\o:= \End_\F(E')$ is an order in $F$. In particular, we have inclusions 
\[ \Z[\pi]\subset \o \subset \o_F,\]
where $\pi$ is the Frobenius of $E'$. 
By \cite[proof of Theorem 4.2, p. 540]{waterhouseAbelianVarietiesFinite1969}, the index $(\o_F\colon \Z[\pi])$ is prime-to-$p$, hence $(\o_F\colon \o)$ is prime-to-$p$. For any $\l \neq p$,  we have isomorphisms $T_\l E' \iso T_\l E$ and \cref{thm:Tate} implies the existence of an isomorphism
\[ \o \otimes \Z_\l = \End_\F(E')\otimes \Z_\l = \End_{\Gal_\F}(T_\l E') \iso \End_{\Gal_\F}(T_\l E)=\End_\F(E)\otimes \Z_\l =\o_F\otimes \Z_\l\]
of $\Z_\l$-algebras. Thus the index $(\o_F \colon \o)$ is prime-to-$\l$. We conclude that $(\o_F\colon \o)$ is not divisible by any prime,  which implies  $\o=\o_F$.  In both cases $F= \Q(\zeta_3)$ and $F=\Q(i)$, the number field $F$ has class number 1. Then, up to isomorphism, there is only one elliptic curve with endomorphism ring $\o_F$, by \cite[Theorem 4.5]{waterhouseAbelianVarietiesFinite1969}. We conclude that $E$ and $E'$ are isomorphic.
\ep 

	\bp[Proof of Proposition \ref{prop:adelicj}] 
For $p$ a prime, we write $j_p=\underline{x}(j(s))_p$. If $s_p=s_{\Q_p}$ is rational, we write $E_p/\Q_p$ for the associated elliptic curve, in which case $j_p=j(E_p)$. For such $p$, we have
\[\rho_{E_{\Q_p}} \iso \restr{\rho_E}{\Gal_{\Q_p}} \iso \restr{\rho_{s}}{\Gal_{\Q_p}}\iso \rho_{s_p} \iso \rho_{E_p}.\]
In terms of Tate-modules, we have $TE_{\Q_p} \iso TE_p$ as $\Gal_{\Q_p}$-modules. Since $\overline{\rho}_{s,2}=1$, the $2$-torsion $E_p[2](\overline{\Q}_p)$ is defined over $\Q_p$.

(1) Let $p$ be a prime.  If $s_p$ is cuspidal, then $j_p= \infty \neq 0 $. Assume that $s_p$ is rational and suppose that $j_p=j(E_p)=0$.   Since $E_p[2](\overline{\Q}_p)$ is defined over $\Q_p$, the elliptic curve $E_p/\Q_p$ has potentially ordinary reduction, by Lemma \ref{lem:potentiallordinary}. We have
\[V_p E_{\Q_p}  \iso  V_pE_p,\]
hence $E_{\Q_p} $ has potentially ordinary reduction too. Since $E$ has no geometric CM, Lemma \ref{lem:nosupersingularandnocm} implies that $j(E_p) \neq 0$, which is a contradiction.

(2) The section $s$ is almost adelic by \cref{lem:potentialgoodreduction}. By \cref{lem:almostadelicintermsofmoduli}, for all but finitely many primes $p$, the section $s_p$ is rational and the associated elliptic curve $E_p/\Q_p$ has good reduction. Let $p\geq 5$ be such a prime and assume that $v_p(j_p)=v_p(j(E_p))>0$. Then the reduction $\widetilde{E}_p/\F_p$  of $E_p$ satisfies $j(\widetilde{E}_p)=0$. Since $E_p[2](\overline{\Q}_p)$ is defined over $\Q_p$, this implies that $\widetilde{E}_p$ is ordinary by Lemma \ref{lem:potentiallordinary} (2). We have
\[T_\l E_p \iso T_\l E_{\Q_p} \text{  for all $\l $,}\]
which implies that $E_{\Q_p}$ has good reduction as well, which we denote by $\widetilde{E}_{\Q_p}/\F_p$. Then
\[T_\l \widetilde{E}_p \iso T_\l\widetilde{E}_{\Q_p} \text{  for all $\l \neq p$.}\] By Lemma \ref{lem:ordinaryfinitefield}, we have $\widetilde{E}_{\Q_p}\iso \widetilde{E}_p$ and hence
\[  j(\widetilde{E}_{\Q_p})=j(\widetilde{E}_p)=0 \in \F_p.\] This implies $v_p(j(E))>0$, which can only happen for finitely many $p$ as $j(E) \in \Q^\times$. 
\ep
\section{Proof of Theorem C}\label{sec:proofofthmC}
The \textbf{Legendre family} is the family of elliptic curves over $\P^1_\Q \setminus \{0,1,\infty\}$ with affine equation 
\[\mathcal{E}_{\mathrm{Leg}}\colon y^2=x(x-1)(x-\lambda), \quad \lambda \in \P^1_\Q \setminus \{0,1,\infty\}.\] 
The classifying map
\[  \P^1_\Q \setminus \{0,1,\infty\} \xrightarrow{\mathcal{E}_{\mathrm{Leg}} } \Ell_\Q\]
is finite \'etale, with $j$-invariant given by
 
 \[ j_{\mathrm{Leg}}:= j\circ \mathcal{E}_{\mathrm{Leg}}\colon \P^1_\Q \setminus \{0,1,\infty\}\longrightarrow \A^1_\Q ,\quad j_{\mathrm{Leg}}(\lambda)=2^8\frac{(\lambda^2-\lambda +1)^3}{\lambda^2(\lambda-1)^2}. \]

\begin{lem}\label{lem:torus}
	Consider the extended $j$-invariant associated to the Legendre family
	\[  j_{\mathrm{Leg}}\colon \P^1_\Q  \longrightarrow  \P^1_\Q.\]
The open subset $\P^1_\Q \setminus j_{\mathrm{Leg}}^{-1}(0) \subset \P^1_\Q$ is a norm-one torus associated with the imaginary quadratic extension $\Q(\zeta_3)/\Q$.

\end{lem}
\bp 
From the explicit formula for $j_{\mathrm{Leg}}(\lambda)$,
we deduce that the fiber over $0$ is described by
\[   j_{\mathrm{Leg}}^{-1}(0) = V(\lambda^2-\lambda +1).\]
For $\zeta_3$ a primitive third root of unity, we have
\[\lambda^2-\lambda +1=(\lambda +\zeta_3)(\lambda +\zeta_3^2),\]
which implies that the morphism 
	\[ u\colon \P^1_{\Q(\zeta_3)} \setminus  j_{\mathrm{Leg}}^{-1}(0) \longrightarrow \G_{m,\Q(\zeta_3)}, \quad  \lambda \longmapsto u(\lambda):=\frac{\lambda + \zeta_3}{\lambda+\zeta_3^2}\]
	is well-defined. Let $\sigma \in \Gal(\Q(\zeta_3)/\Q)$ be the non-trivial element. Then $u$ satisfies 
\[ \sigma. u(\lambda)= \frac{\lambda + \zeta_3^2}{\lambda+\zeta_3}= u(\lambda)^{-1}. \]
Therefore $u$ induces an isomorphism
\[  u \colon \P^1_{\Q} \setminus  j_{\mathrm{Leg}}^{-1}(0) \lisim \ker( N\colon \mathrm{Res}_{\Q(\zeta_3)/\Q}\G_{m}\to \G_m). \qedhere       \]
\ep 
For every prime $\l$, the $\l$-adic Tate module of the 
Legendre family defines a monodromy representation
\[
\rho_{\mathcal{E}_\Leg,\l}\colon
\pi_1(\P^1_\Q\setminus\{0,1,\infty\})
\longrightarrow\GL_2(\Z_\l).
\] Since $\mathcal{E}_\Leg[2]\iso(\Z/2\Z)^2$ is constant, 
the mod $2$ representation $\overline{\rho}_{\mathcal{E}_\Leg,2}$ is trivial. The classifying morphism
\[ \mathcal{E}_\Leg\colon\P^1_\Q\setminus\{0,1,\infty\}\to\Ell_\Q \]
defines a map on sections 
\[\mathscr{S}_{\pi_1(\P^1_\Q\setminus\{0,1,\infty\}/\Q)} \longrightarrow \mathscr{S}_{\pi_1(\Ell_\Q/\Q)}, \quad s \longmapsto s_\Ell. \]
For a section 
$s\in\mathscr{S}_{\pi_1(\P^1_\Q\setminus\{0,1,\infty\}/\Q)}$ and $\l$ a prime,
we write
\[
\rho_{s,\l}:=\rho_{\mathcal{E}_\Leg,\l}\circ s =\rho_\l \circ s_\Ell  .
\]
In particular, we have $\overline{\rho}_{s,2}=1$ for all $s \in \mathscr{S}_{\pi_1(\P^1_\Q\setminus\{0,1,\infty\}/\Q)}$.

We denote by  $i\colon U_0\hookrightarrow \P^1_\Q \setminus \{0,1,\infty\}$ the intersection of $ \P^1_\Q \setminus \{0,1,\infty\}$ and  $T:=\P^1_\Q \setminus j_{\mathrm{Leg}}^{-1}(0)$ in $\P^1_\Q$.
\begin{prop}\label{prop:almostadelicimpliesrational}
	Let $s \in \mathscr{S}^\mathrm{Sel}_{\pi_1(U_0/\Q)}$ be a Selmer section such that $i(s)  \in \mathscr{S}^\Sel_{\pi_1(\P^1_\Q \setminus \{0,1,\infty\} /\Q)}$ is almost adelic. Then $s$ is geometric.
\end{prop}
\bp  We consider the following commutative diagram
\[\begin{tikzcd}
	& {U_0} && {\P^1_\Q \setminus \{0,1,\infty\}} \\
	T && {\P^1_\Q} & {\Ell_\Q} \\
	&&& {\A^1_\Q} \\
	{\P^1_\Q\setminus\{0\}} && {\P^1_\Q.}
	\arrow["i", hook, from=1-2, to=1-4]
	\arrow["{i_T}"', hook, from=1-2, to=2-1]
	\arrow[hook', from=1-4, to=2-3]
	\arrow["{\mathcal{E}_\mathrm{Leg}}", from=1-4, to=2-4]
	\arrow[hook, from=2-1, to=2-3]
	\arrow["{j_{\mathrm{Leg}}}", from=2-1, to=4-1]
	\arrow["{j_{\mathrm{Leg}}}", from=2-3, to=4-3]
	\arrow["j", from=2-4, to=3-4]
	\arrow[hook', from=3-4, to=4-3]
	\arrow[from=4-1, to=4-3]
\end{tikzcd}\]
We write $s_\Ell \in \mathscr{S}_{\pi_1(\Ell_\Q/\Q)}$ for the section induced by $i(s)$. Since $i(s)$ is almost adelic, the section $s_\Ell$ is almost adelic. By Proposition \ref{prop:almostadeliccharacterization}, we find an elliptic curve $E/\Q$ with $\rho_{s_\Ell} \iso \rho_E$. Since $s_\Ell$ lifts to $\P^1_\Q \setminus \{0,1,\infty\}$, we have $\overline{\rho}_{s_\Ell,2}=1$. The associated adelic points satisfy
\[\underline{x}(s) =\underline{x}(i(s))\in \P^1(\A_\Q)_\bullet.\]

Case 1: Assume that $E$ has geometric CM. Then $E$ has potential good reduction and  $s_{\Ell}$ is adelic by \cref{lem:potentialgoodreduction}. The classifying morphism $\mathcal{E}_\Leg$ is finite (\'etale), hence $i(s)$ is adelic by \cref{lem:sectionfinitemorphism}. Since $\P^1_\Q \setminus \{0,1,\infty\}$ admits a non-constant unit, $i(s)$ is geometric by \cref{thm:Stix}. Therefore $s$ is geometric by \cref{cor:geometricopenimmersion}.
 
 Case 2: Assume that $E/\Q$ has no geometric CM. 
The morphism $j_\mathrm{Leg}$ restricts to a finite map
 \[ j_\mathrm{Leg}\colon T \longrightarrow \P^1_\Q\setminus \{0\}.\]
 By Proposition \ref{prop:adelicj}, we have 
 \[ j_\mathrm{Leg}(\underline{x}(s))=j_\mathrm{Leg}(\underline{x}(i(s))) =\underline{x}(j(s_\Ell)) \in (\P^1_\Q \setminus 0)(\A_\Q)_\bullet,\]
which implies 
\[i_T(\underline{x}(s))=\underline{x}(s)  \in j_\mathrm{Leg}^{-1}( (\P^1_\Q \setminus 0)(\A_\Q)_\bullet )=T(\A_\Q)_\bullet,\]
by \cref{lem:almostadelicpointspreimage}.  The curve $T$ is a suitable norm-one torus by \cref{lem:torus}, so that $s$ is geometric by \cref{thm:Stix}.
\ep 
 
For a section $s \in \mathscr{S}_{\pi_1(U_0/\Q)}$ and $\l$ a prime, we set  
 \[\rho_{s,\l}:= \rho_{i(s),\l}\colon \Gal_\Q\longrightarrow \GL_2(\Z_\l), \]
where $i(s) \in  \mathscr{S}_{\pi_1(\P^1_\Q \setminus \{0,1,\infty\}/\Q)}$ is the induced section.
 
\begin{thm}\label{thm:resultonU_0}
Let $s \in\mathscr{S}^\Sel_{\pi_1(U_0/\Q)}$ be a Selmer section. Then $s$ is geometric if and only if one of the following holds:
\be[label=\textup{(\roman*)}]
\item The residual representation $\overline{\rho}_{s,\l}$ is reducible for some prime $\l\geq 5$.
\item The $\l$-adic representation $\rho_{s,\l}\otimes \Q_\l$ is irreducible and unramified outside finitely many primes for some prime $\l\geq 5$.
\ee 
\end{thm}
\bp 
Let $s \in\mathscr{S}^\Sel_{\pi_1(U_0/\Q)}$ be a Selmer section. We denote by $i(s) \in  \mathscr{S}^\Sel_{\pi_1(\P^1_\Q \setminus \{0,1,\infty\} /\Q)}$ and $s_{\Ell}  \in \mathscr{S}^\Sel_{\pi_1(\Ell_\Q/\Q)}$ the Selmer sections induced by the composition 
\[ U_0 \xrightarrow{i}\P^1_\Q \setminus \{0,1,\infty\}  \xrightarrow{\mathcal{E}_\Leg} \Ell_\Q. \]
 By definition, we have 
\[\rho_{s,\l}\iso \rho_{i(s),\l}\iso \rho_{s_\Ell,\l}\]
for all primes $\l$.

Suppose $s$ is geometric.  If $s$ is rational, then $s_\Ell$ is rational, induced by some elliptic curve $E/\Q$. Then $\rho_{s,\l}\otimes \Q_\l$ corresponds to the representation of the Tate module $V_\l E$, which is irreducible, see the argument given in the proof of \cref{prop:almostadeliccharacterization}. If $s$ is cuspidal, then $\overline{\rho}_{s,\l}$ is reducible, see \cref{prop:structureofrepofcusp}.

Assume condition (i).  Using \cref{cor:geometricopenimmersion} and \cref{lem:sectionfinitemorphism}, it suffices to prove that $s_\Ell$ is geometric. Since $\overline{\rho}_{s,\l}=\overline{\rho}_{s_\Ell,\l}$ is reducible and $\overline{\rho}_{s,2}=\overline{\rho}_{s_\Ell,2}$ is trivial, the section $s_\Ell$ lifts to a Selmer section $\tilde{s}_{\Ell}$ of the finite \'etale cover 
\[ \U:=\mathcal{Y}_0(\l)\times_{\Ell_\Q} \mathcal{Y}(2) \longrightarrow \Ell_\Q.\]
By \cite[p.343, (11.3.5)]{katzArithmeticModuliElliptic1985}, there is an isomorphism $\mathcal{Y}_0(4)\iso  \mathcal{Y}(2)$, which on points, replaces an elliptic curve $E$ by a $2$-isogenous elliptic curve $E'$. Since $\l$ is odd, a $2$-isogeny induces an isomorphism $E[\l]\iso E'[\l]$. Hence, we have an isomorphism $\U \iso\mathcal{Y}_0(4\l)$. In particular, the smooth completion of the coarse moduli space is the curve $X_0(4\l)$. As $\l\geq 5$, the genus is at least 1 and we have 
\[X_0(4\l)(\A_\Q)_\bullet^\fcov = X_0(4\l)(\Q),\]
by \cite[Corollary 8.8]{stollFiniteDescentObstructions2007}. Therefore any Selmer section of $\U/\Q$ is geometric by \cref{prop:adelicpointbehavioursections}. We conclude that $\tilde{s}_\Ell$ is geometric,  and consequently $s_\Ell$ is geometric.

Assume condition (ii).  By \cref{prop:almostadeliccharacterization}, the section $s_\Ell$ is almost adelic. Since 
\[\P^1_\Q\setminus \{0,1,\infty\}\xrightarrow{\mathcal{E}_\Leg} \Ell_\Q\] 
is finite (\'etale), the section $i(s)$ is almost adelic by \cref{lem:sectionfinitemorphism}. Therefore $s$ is geometric by Theorem \ref{prop:almostadelicimpliesrational}. 
\ep 

\section{Consequences for the birational section  conjecture over \texorpdfstring{$\Q$}{Q}}\label{sec:consequencesforbsc}
In this section, we deduce consequences of \cref{thm:resultonU_0} for the birational section conjecture. Let $V/k$ be a geometrically connected curve over a field 
$k$ of characteristic zero, with smooth completion 
$V\subset X$ and function field $k(V)=k(X)$. We have an exact sequence 
\[1 \to \Gal_{\bar{k}(V)}\to \Gal_{k(V)} \to \Gal_k \to 1,\]
whose set of sections up to $ \Gal_{\bar{k}(V)}$-conjugacy is denoted by $\mathscr{S}_{\pi_1(k(V)/k)}$. The elements of $\mathscr{S}_{\pi_1(k(V)/k)}$ are called \textbf{birational sections}. For a closed point $x\in X$, the decomposition subgroup 
\[D_x \subset  \Gal_{k(X)} =  \Gal_{k(V)}  \]
is the stabilizer of a prolongation of the discrete valuation $v_x$ to the algebraic closure of $k(X)$. The decomposition subgroup $D_x$ is well-defined up to conjugation. A birational section $s \in \mathscr{S}_{\pi_1(k(V)/k)}$ is called geometric if
\[s(\Gal_k) \subset D_x\]
for some $k$-rational point $x\in X(k)$. The image of the natural map
\[ \mathscr{S}_{\pi_1(k(V)/k)}\to \mathscr{S}_{\pi_1(V/k)}\]
is the subset of \textbf{birationally liftable} sections $\mathscr{S}^\bir_{\pi_1(V/k)}\subset \mathscr{S}_{\pi_1(V/k)}$. 

As in \cref{sec:proofofthmC}, for every prime $\l$, we denote by 
\[\rho_{\mathcal{E}_\Leg,\l}\colon \pi_1(\P^1_\Q \setminus \{0,1,\infty\})\longrightarrow \GL_2(\Z_\l)\]
the $\l$-adic representation associated to the Legendre family. For a section $s \in   \mathscr{S}_{\pi_1(\P^1_\Q \setminus \{0,1,\infty\}/\Q)}$, we write $\rho_{s,\l}:=\rho_{\mathcal{E}_\Leg,\l}\circ s$.
 \begin{thm}\label{thm:mainresultforbsc}
	A birationally liftable section $s \in   \mathscr{S}^\mathrm{bir}_{\pi_1(\P^1_\Q \setminus \{0,1,\infty\}/\Q)}$ is geometric if and only if  one of the following holds:
	\be[label=\textup{(\roman*)}]
	\item The residual representation $\overline{\rho}_{s,\l}$ is reducible for some prime $\l\geq 5$.
	\item The $\l$-adic representation $\rho_{s,\l}\otimes \Q_\l$ is irreducible and unramified outside finitely many primes for some $\l\geq 5$. 
	\ee 
\end{thm}
\bp

Let $s \in  \mathscr{S}^\mathrm{bir}_{\pi_1(\P^1_\Q \setminus \{0,1,\infty\}/\Q)}$ be a birationally liftable section. Let $i\colon U_0 \hookrightarrow \P^1_\Q \setminus \{0,1,\infty\}$  denote the dense open where the $j$-invariant of the Legendre family $j_\Leg$ is non-zero. Since $s$ is birationally liftable, $s$ lifts to a birationally liftable section $s_0 \in    \mathscr{S}^\mathrm{bir}_{\pi_1(U_0/\Q)}$ such that $i(s_0)=s$. Any birationally liftable section is Selmer, see \cite[Proposition 1]{stixBirationalSectionConjecture2015}. By definition, we have 
\[ \rho_{s_0,\l}= \rho_{i(s_0),\l}=\rho_{s,\l}.\]
Therefore \cref{thm:resultonU_0} implies that $s_0$ is geometric if and only if conditions (i) or (ii) are satisfied.  By \cref{cor:geometricopenimmersion}, $s$ is geometric if and only if $s_0$ is geometric, which concludes the proof.
\ep 
To derive consequences for arbitrary curves, we recall a few well-known lemmas. A non-constant rational map $f\colon  V \dashrightarrow \P^1_k$ induces a homomorphism $f\colon \Gal_{k(V)}\hookrightarrow \Gal_{k(\P^1)}$ and hence a map of birational sections 
\[f\colon  \mathscr{S}_{\pi_1(k(V)/k)} \longrightarrow  \mathscr{S}_{\pi_1(k(\P^1)/k)},\quad s \longmapsto f(s).\]
We have the following.
\begin{lem}\label{lem:geometricityalongrationalmap}
	Let $f\colon V \dashrightarrow \P^1_k$ be a non-constant rational map and $s \in \mathscr{S}_{\pi_1(k(V)/k)}$ a  birational section. Then $s$ is geometric if and only if the induced section $f(s) \in  \mathscr{S}_{\pi_1(k(\P^1)/k)}$ is geometric.
\end{lem}
\bp 
The rational map $f$ induces a finite extension of function fields $k(V)/k(\P^1)$ and hence an inclusion 
\[ f\colon \Gal_{k(V)}\hookrightarrow \Gal_{k(\P^1)}.\]
If $s$ is geometric, then clearly $f(s)$ is geometric. Suppose $f(s)$ is geometric. Then there is a $k$-rational point $y \in \P^1(k)$ such that
\[ f(s)(\Gal_k) \subset D_y \subset \Gal_{k(\P^1)},\] 
where $D_y \subset \Gal_{k(\P^1)}$ is the decomposition subgroup associated to $y$. Then
\[ s(\Gal_k) \subset D_x =  D_y \cap  \Gal_{k(V)} \subset \Gal_{k(V)}    \]
for some closed point $x$ of the smooth completion $V\subset X$ in the fiber above $y$. Since $D_x$ contains $s(\Gal_k)$, the residue field of $x$ is equal to $k$. Therefore $x$ is  $k$-rational and $s$ is geometric.
\ep 
\begin{lem}\label{lem:birationaltobirationallyliftable}
	Assume that $k$ is a number field, $V/k$ is a geometrically connected curve and $W\subset V$ is a dense open such that $W$ is hyperbolic. Let $s\in \mathscr{S}_{\pi_1(k(V)/k)}$ be a birational section and $s_{W}  \in \mathscr{S}^\bir_{\pi_1(W/k)}$ the birationally liftable section determined by the quotient $\Gal_{k(V)}\twoheadrightarrow \pi_1(W)$. Then $s$ is geometric if and only if $s_W$ is geometric.
\end{lem}
\bp
Replacing $V$ by $W$, we may assume that $W=V$ and that
$V$ is hyperbolic. If $s$ is geometric, then clearly so
is $s_V$. Conversely, suppose that $s_V$ is geometric.
For any dense open $i\colon U\hookrightarrow V$, the quotient
\[
\Gal_{k(V)}\twoheadrightarrow \pi_1(U)
\overset{i}{\twoheadrightarrow} \pi_1(V)
\]
induces a birationally liftable section
$s_U\in \mathscr{S}^\bir_{\pi_1(U/k)}$ such that
$i(s_U)=s_V$.
Since birationally liftable sections are Selmer
\cite[Proposition 1]{stixBirationalSectionConjecture2015},
it follows from \cref{cor:geometricopenimmersion} that
$s_U$ is geometric.

By the injectivity in the section conjecture,
all $s_U$ are associated with the same $k$-rational
point $x$ of the smooth completion $V\subset X$. Consequently, the subgroups $s_U(\Gal_k)$ are contained in compatible decomposition 
subgroups $D_{U,x}\subset\pi_1(U)$ associated with $x$. Passing to the inverse limit over all dense open
$U\subset V$, we conclude 
\[
s(\Gal_k)\subset \lim_{U}D_{U,x}=D_x.
\]
Hence $s$ is geometric.
\ep
Let $V/\Q$ be a geometrically connected curve and $f\colon  V\dashrightarrow \P_\Q^1$ a non-constant rational map. For every prime $\l$, pulling back the $\l$-adic representation
$\rho_{\mathcal{E}_\Leg,\l}$ along $f$, we obtain a representation 
 \[ \rho_{V,f,\l}\colon \Gal_{\Q(V)} \xrightarrow{f} \Gal_{\Q(\P^1)} \twoheadrightarrow \pi_1(\P^1_\Q\setminus \{0,1,\infty\})\xrightarrow{\rho_{\mathcal{E}_\Leg,\l}} \GL_2(\Z_\l). \]
Thus, a birational section $s \in  \mathscr{S}_{\pi_1(\Q(V)/\Q)}$ determines a Galois representation
 \[\rho_{s,f,\l}:=\rho_{V,f,\l}\circ s \colon \Gal_\Q \longrightarrow \GL_2(\Z_\l).\] As a consequence, we obtain a new characterization of the birational section conjecture over $\Q$.

 \begin{thm}\label{thm:bscforallcurves}
 	Let $V/\Q$ be a geometrically connected curve and $s \in  \mathscr{S}_{\pi_1(\Q(V)/\Q)}$ a birational section. Then $s$ is geometric if and only if for some (equivalently, for every) non-constant rational map $f\colon  V\dashrightarrow \P_\Q^1$ one of the following holds:
 	\be[label=\textup{(\roman*)}]
 	\item The residual representation $\overline{\rho}_{s,f,\l}$ is reducible for some prime $\l\geq 5$.
 	\item The $\l$-adic representation $\rho_{s,f,\l}\otimes \Q_\l$ is irreducible and unramified outside finitely many primes for some $\l\geq 5$.
 	\ee 
 \end{thm} 
 \bp 
 Let $s \in  \mathscr{S}_{\pi_1(\Q(V)/\Q)}$ be a birational section. A non-constant rational map $f\colon V\dashrightarrow \P^1_\Q$ induces a birational section $t=f(s) \in  \mathscr{S}_{\pi_1(\Q(\P^1)/\Q)}$. The quotient 
 \[ \Gal_{\Q(\P^1)}\twoheadrightarrow \pi_1(\P^1_\Q \setminus \{0,1,\infty\}) \] determines a birationally liftable section $t^\bir \in\mathscr{S}^\mathrm{bir}_{\pi_1(\P^1_\Q \setminus \{0,1,\infty\}/\Q)}$ and we have
 \[ \rho_{s,f,\l} \iso  \rho_{t^\bir,\l}\]
 for all primes $\l$. By \cref{lem:geometricityalongrationalmap} and \cref{lem:birationaltobirationallyliftable}, the birational section $s$ is geometric if and only if the birationally liftable section $t^\bir$ is geometric. Therefore the assertion follows from \cref{thm:mainresultforbsc}.
 \ep 
\bibliographystyle{amsalpha}
\bibliography{aGL2characterizationofbscoverQ_bib}
\end{document}